\documentclass{article}\usepackage{amsmath}

\usepackage{amssymb}
\usepackage[margin=1in]{geometry}

\newtheorem{theorem}{Theorem}

\newtheorem{corollary}[theorem]{Corollary}

\newtheorem{definition}[theorem]{Definition}

\newtheorem{lemma}[theorem]{Lemma}

\newtheorem{proposition}[theorem]{Proposition}
\newtheorem{remark}[theorem]{Remark}

\newenvironment{proof}[1][Proof]{\noindent\textbf{#1.} }{\ \rule{0.5em}{0.5em}}

\begin{document}

\begin{center}
    {\LARGE \bfseries  Localization and Finite-Length Modules for the Takiff Algebra of $\mathfrak{sl}_2$  \par}
    \vspace{1em}
    {\large A.Babichenko \footnote{babichenkoandrei@gmail.com} \par}
    \vspace{2em}
\end{center}

\begin{abstract}
We study a category of modules over an Ore localization of
the universal enveloping algebra of the Takiff algebra of
$\mathfrak{sl}_2$, obtained by inverting the two commuting
negative-root generators. The corresponding localized Verma
modules are shown to be simple and to have infinite-dimensional
weight spaces. We define the finite-length Serre subcategory
generated by these modules and give an intrinsic description
of its objects. Using a differential-operator realization of
the localized algebra, we compute all first extension groups
between simple objects. We further investigate the Loewy
structure of indecomposable modules, construct uniserial
modules of arbitrary finite length, and describe the
contragredient duality and block decomposition of the
category. In particular, we show that the category has no
nonzero projective or injective objects and that every block
has wild representation type.
\end{abstract}

\section{Introduction}

The Bernstein--Gelfand--Gelfand category $\mathcal O$ is a fundamental
setting in the representation theory of finite-dimensional reductive
Lie algebras. Its objects are finitely generated weight modules on
which the positive nilpotent subalgebra acts locally finitely. The
category has a well-developed highest-weight theory, with Verma
modules, simple quotients, and a rich structure of blocks and
extensions \cite{BGG,Humphreys}.

There are, however, important classes of weight modules which lie
outside category $\mathcal O$. The study of modules with
finite-dimensional weight spaces provides one natural broader
framework. Fernando's structural results relate simple modules in
this setting to torsion-free modules over suitable Levi subalgebras
and parabolic induction \cite{Fernando}. Mathieu obtained a
classification of irreducible weight modules for reductive Lie
algebras and developed methods involving localization and twisting
of modules \cite{Mathieu}. These results illustrate how methods
related to localization can extend the reach of highest-weight
representation theory, although the resulting categories and their
weight-space conditions are different from those considered here.

A related construction in the setting of category $\mathcal O$ is
provided by twisting functors; see, for example,
\cite{AndersenStroppel}. For Takiff Lie algebras, the category
$\mathcal O$ for Takiff $\mathfrak{sl}_2$ was studied by
Mazorchuk and S\"oderberg \cite{MazorchukSoderberg}, while Chaffe
developed a corresponding theory for Takiff algebras associated with
general reductive Lie algebras, including analogues of parabolic
induction and twisting functors \cite{Chaffe}. These works provide
the highest-weight representation-theoretic background for the
present investigation.

Another relevant contribution is Zhu's study of simple
modules over the Takiff algebra of $\mathfrak{sl}_2$
\cite{Zhu}. In particular, Zhu classifies modules that
are free of rank one over the enveloping algebra of a
natural Cartan subalgebra and uses duality and Mathieu's
twisting functors to construct further families of simple
weight modules. The approach of the present paper is
different: rather than constructing particular classes
of simple modules over the original algebra, we study
the finite-length category arising from a simultaneous
Ore localization at the two negative-root generators,
with emphasis on extensions and the structure of
indecomposable modules.

The aim of this paper is different. We consider the Takiff algebra
\[
\mathfrak g=\mathfrak{sl}_2\otimes
\mathbb C[\varepsilon]/(\varepsilon^2)
\]
and localize its universal enveloping algebra at the two commuting
negative-root generators $f$ and $\bar f$. Put $U=U(\mathfrak g)$ and
\[
F=\{f^i\bar f^{\,j}:i,j\in\mathbb Z_{\geq0}\},
\qquad U_F=F^{-1}U.
\]
The corresponding localization functor is
\[
\mathsf L_F:U\text{-}\mathrm{Mod}\longrightarrow
U_F\text{-}\mathrm{Mod},
\qquad
\mathsf L_F(M)=U_F\otimes_U M.
\]
In particular, the localized Verma modules studied below are
\[
\Delta_F(\lambda,\bar\lambda)
=U_F\otimes_U\Delta(\lambda,\bar\lambda).
\]

It is important to distinguish this full Ore localization from the
localization used in the construction of twisting functors. In the
latter construction, localization is combined with a quotient
bimodule and an automorphism implementing the relevant reflection;
it is therefore not the same functor as $\mathsf L_F$. In particular,
on a $U_F$-module both $f$ and $\bar f$ act invertibly. The
triangular decomposition used here has
$\mathfrak n_-=\langle f,\bar f\rangle$ and
$\mathfrak n_+=\langle e,\bar e\rangle$, so comparisons with
constructions in category $\mathcal O$ must also take account of
the chosen localization direction.

We study the finite-length Serre subcategory $\mathcal R$ of
$U_F$-modules generated by the localized Verma modules. The
localized Verma modules have infinite-dimensional $h$-weight spaces;
thus the category considered here does not fall within the usual
framework of weight modules with finite-dimensional weight spaces.
Nor is $\mathcal R$ identified with the image of any of the
previously studied categories $\mathcal O$. Indeed, every
$U_F$-module is the localization of its restriction to $U$, but
that restriction need not satisfy the finiteness, weight, or
local-finiteness conditions defining a category $\mathcal O$.
Conversely, exactness of Ore localization does not imply that every
extension between localized modules descends to an extension in
category $\mathcal O$. These distinctions motivate studying
$\mathcal R$ as a category in its own right.

The paper first develops the ordinary and localized Verma modules
and establishes their basic properties. We then investigate the
localized category $\mathcal R$, including its simple objects,
extension groups, indecomposable modules, duality, and block
structure.

{\bf  Disclosure of AI use}.  We have chosen the strategy of research without usage of AI, and used OpenAI’s ChatGPT 
to assist in the construction and improvement of proofs of assertions, and to polish the exposition. 
We worked out the final mathematical arguments and take full responsibility for its content and
correctness.

\section{Notations}

Let
\[
\mathfrak g=\mathfrak{sl}_2\otimes
\mathbb C[\varepsilon]/(\varepsilon^2)
\]
be the Takiff algebra. We use the generators
\[
e,\ f,\ h,\ \bar e,\ \bar f,\ \bar h,
\]
with nonzero commutation relations
\begin{align*}
[h,e]&=2e, & [h,f]&=-2f, & [e,f]&=h,\\
[h,\bar e]&=2\bar e, &
[h,\bar f]&=-2\bar f, &
[e,\bar f]&=\bar h,\\
[\bar e,f]&=\bar h, &
[\bar h,e]&=2\bar e, &
[\bar h,f]&=-2\bar f.
\end{align*}
All commutators not determined by these relations and
antisymmetry are zero. In particular,
\[
[f,\bar f]=0,\qquad
[\bar e,\bar f]=0,\qquad
[\bar h,\bar f]=0.
\]

The span of $\{\overline{e},\overline{f},\overline{h}\}$ forms an abelian ideal. In what follows we use the following triangular decomposition $\mathfrak{g}=\mathfrak{n}%
_{-}\oplus \overline{\mathfrak{h}}\oplus \mathfrak{n}_{+}$, where
\[
\mathfrak{n}_{-}=\langle f,\overline{f}\rangle ,\mathfrak{n}_{+}=\langle e,%
\overline{e}\rangle ,\overline{\mathfrak{h}}=\langle h,\overline{h}\rangle .
\]


\section{Ordinary and localized Verma modules}

Let $U=U(\mathfrak g)$. In the Takiff algebra under consideration,
$
[f,\overline f]=0,
$
and both $\operatorname{ad}f$ and
$\operatorname{ad}\overline f$ are locally nilpotent on
$\mathfrak g$. Since these adjoint operators extend to derivations
of $U$, they are locally nilpotent on $U$ as well: every element
of $U$ is a finite linear combination of products of elements of
$\mathfrak g$, and the derivation rule implies local nilpotence on
each such product.

Set
\[
F=\{f^i\overline f^{\,j}:i,j\in\mathbb Z_{\geq0}\}.
\]
This is a multiplicatively closed subset of $U$ containing $1$.

We are going to extend the algebra and its modules using Ore localization. The existence of Ore localization for Takiff algebra is known \cite{Chaffe,McConnellRobson}. A sufficient condition for the existence of an Ore localization is the Ore condition. Recall that a multiplicative subset $F$ of ring $U$ satisfies left (right) Ore condition if for any $r\in U, ~s\in F$ there exist $r'\in U, ~s'\in F$ such that $s'r=r's$ ($rs'=sr'$) respectively. For completeness we prove these conditions in Proposition~\ref{prop:ore-F} in Appendix.

\begin{definition}\label{def:ore-localization-UF}
Let $F=\{f^i\overline f^{\,j}:i,j\in\mathbb Z_{\geq0}\}$.
By Proposition~\ref{prop:ore-F}, the set $F$ satisfies
the left and right Ore conditions in $U=U(\mathfrak g)$.
The notation $F^{-1}U$ denotes the ring of left Ore fractions,
whose elements are represented by fractions $s^{-1}u$ with
$s\in F$ and $u\in U$; similarly, $UF^{-1}$ denotes the
ring of right Ore fractions, represented by $us^{-1}$. Since
both Ore conditions hold, these two rings are canonically
isomorphic. We denote their common value by
\[
U_F=F^{-1}U=UF^{-1}.
\]
Thus every element of $F$ becomes invertible in $U_F$.
\end{definition}

\begin{corollary}\label{cor:ore-localization}
The Ore localization $U_F$ exists. Moreover, the canonical homomorphism
\[
U\longrightarrow U_F
\]
is injective.
\end{corollary}

\begin{proof}
By the Poincar\'e--Birkhoff--Witt theorem, the universal
enveloping algebra $U(\mathfrak g)$ of the finite-dimensional
Lie algebra $\mathfrak g$ is a domain. Hence every element
of $F$ is regular, that is, neither a left nor a right
zero divisor. The canonical homomorphism into the Ore
localization is therefore injective.
\end{proof}

\subsection{Two-parameter Verma modules}

A natural generalization gives the PBW basis of $U_F$:

\begin{proposition}\label{prop:PBW-basis-localized-algebra}
The elements
\[
f^i\bar f^j h^a\bar h^b e^c\bar e^d,
\qquad
i,j\in\mathbb Z,\quad
a,b,c,d\in\mathbb Z_{\geq0},
\]
form a vector-space basis of $U_F$. In particular,
\[
\mathbb C[f^{\pm1},\bar f^{\pm1}]
\]
is a Laurent polynomial subalgebra of $U_F$.
\end{proposition}

\begin{proof}
Choose the PBW ordering
\[
f,\ \bar f,\ h,\ \bar h,\ e,\ \bar e.
\]
The PBW theorem gives the corresponding ordered monomial basis
of $U$, with nonnegative exponents of $f$ and $\bar f$.

The Ore localization adjoins inverses of the two commuting
elements $f,\bar f$. Commuting these inverses through the
remaining generators using the localized commutation relations
puts every element of $U_F$ into a linear combination of
ordered monomials of the displayed form.

For linear independence, use the PBW filtration and the induced
localization of its associated graded algebra. The associated
graded algebra of $U$ is the polynomial algebra
$\operatorname{Sym}(\mathfrak g)$. The principal symbols of
$f$ and $\bar f$ are distinct polynomial variables, so
localizing at their powers gives
\[
\operatorname{gr}(U_F)
\simeq
\mathbb C[f^{\pm1},\bar f^{\pm1},h,\bar h,e,\bar e].
\]
Its Laurent monomials are linearly independent. Consequently,
the ordered monomials displayed in the proposition are linearly
independent in $U_F$, as required.
\end{proof}

Let
\[
\mathfrak b=\operatorname{span}
\{h,\bar h,e,\bar e\}.
\]
For $\lambda,\bar\lambda\in\mathbb C$, let
$\mathbb C_{\lambda,\bar\lambda}$ be the one-dimensional
$\mathfrak b$-module on which $e,\bar e$ act by zero and
$h,\bar h$ act by $\lambda,\bar\lambda$, respectively.

\begin{definition}\label{def:ordinary-Verma}
We define the {\it ordinary Verma module} or just {\it Verma module} in what follows :
\[
\Delta(\lambda,\bar\lambda)
=
U\otimes_{U(\mathfrak b)}\mathbb C_{\lambda,\bar\lambda},
\]
and denote its highest-weight generator by $v_{\lambda,\bar\lambda}$.
Thus
\[
\begin{aligned}
h v_{\lambda,\bar\lambda}
 &=\lambda v_{\lambda,\bar\lambda},\\
\bar h v_{\lambda,\bar\lambda}
 &=\bar\lambda v_{\lambda,\bar\lambda},\\
e v_{\lambda,\bar\lambda}
 &=\bar e v_{\lambda,\bar\lambda}=0.
\end{aligned}
\]
\end{definition}

\begin{proposition}\label{prop:PBW-basis-injectivity-localiz}
The Verma module $\Delta(\lambda,\bar\lambda)$ has basis
\[
\{f^m\bar f^n v_{\lambda,\bar\lambda}:
m,n\in\mathbb Z_{\geq0}\}.
\]
The canonical map
\[
\Delta(\lambda,\bar\lambda)
\longrightarrow
U_F\otimes_U\Delta(\lambda,\bar\lambda),
\qquad
v\longmapsto 1\otimes v,
\]
is injective. Moreover, the localized module is naturally
isomorphic to
\[
U_F\otimes_{U(\mathfrak b)}\mathbb C_{\lambda,\bar\lambda},
\]
and has basis
\[
\{f^i\bar f^j v_{\lambda,\bar\lambda}:
i,j\in\mathbb Z\},
\]
where the last notation denotes $1\otimes
v_{\lambda,\bar\lambda}$ acted on by $f^i\bar f^j$.
\end{proposition}

\begin{proof}
The PBW theorem applied to the triangular decomposition
\[
\mathfrak g
=\operatorname{span}\{f,\bar f\}
\oplus\mathfrak b
\]
gives the stated basis of the ordinary Verma module.

Since $f$ and $\bar f$ commute, left multiplication by
either element shifts the corresponding exponent in this basis.
It follows that multiplication by every element of $F$ is
injective on $\Delta(\lambda,\bar\lambda)$. The kernel
criterion for Ore localization therefore implies that the
canonical map to $U_F\otimes_U\Delta(\lambda,\bar\lambda)$
is injective.

The associativity of induction gives
\[
\begin{aligned}
U_F\otimes_U\Delta(\lambda,\bar\lambda)
&=
U_F\otimes_U
\bigl(U\otimes_{U(\mathfrak b)}
\mathbb C_{\lambda,\bar\lambda}\bigr)\\
&\cong
U_F\otimes_{U(\mathfrak b)}
\mathbb C_{\lambda,\bar\lambda}.
\end{aligned}
\]
Finally, the PBW basis of $U_F$ from the preceding proposition
shows that this induced module has basis
\[
\{f^i\bar f^j v_{\lambda,\bar\lambda}:i,j\in\mathbb Z\}.
\]
\end{proof}

The Proposition~\ref{prop:PBW-basis-injectivity-localiz} gives a basis for the following definition:

\begin{definition}\label{def:localized-Verma}
For $\lambda,\bar\lambda\in\mathbb C$, the localized Verma
module is the left $U_F$-module
\[
\Delta_F(\lambda,\bar\lambda)
:=
U_F\otimes_U\Delta(\lambda,\bar\lambda).
\]
We regard $\Delta(\lambda,\bar\lambda)$ as a
$\mathfrak g$-submodule of $\Delta_F(\lambda,\bar\lambda)$
via the injective canonical map from Proposition
\ref{prop:PBW-basis-injectivity-localiz}.

We use the same symbol $v_{\lambda,\bar\lambda}$ for the
highest-weight vector and its image in the localized module.
In particular, the localized module has basis
\[
\left\{
f^i\bar f^{\,j}v_{\lambda,\bar\lambda}:
i,j\in\mathbb Z
\right\},
\]
whereas the ordinary Verma module has basis
\[
\left\{
f^m\bar f^{\,n}v_{\lambda,\bar\lambda}:
m,n\in\mathbb Z_{\geq0}
\right\}.
\]
\end{definition}

\begin{proposition}\label{prop:action-of-generators}
For all $i,j\in\mathbb Z$, the generators act on the localized
Verma module as follows:
\begin{align}
h(f^i\bar f^jv_{\lambda,\bar\lambda})
&=(\lambda-2i-2j)
  f^i\bar f^jv_{\lambda,\bar\lambda},
\label{eq:loc-h}\\
\bar h(f^i\bar f^jv_{\lambda,\bar\lambda})
&=\bar\lambda f^i\bar f^jv_{\lambda,\bar\lambda}
 -2i f^{i-1}\bar f^{j+1}v_{\lambda,\bar\lambda},
\label{eq:loc-barh}\\
f(f^i\bar f^jv_{\lambda,\bar\lambda})
&=f^{i+1}\bar f^jv_{\lambda,\bar\lambda},
\label{eq:loc-f}\\
\bar f(f^i\bar f^jv_{\lambda,\bar\lambda})
&=f^i\bar f^{j+1}v_{\lambda,\bar\lambda},
\label{eq:loc-barf}\\
e(f^i\bar f^jv_{\lambda,\bar\lambda})
&=i(\lambda-2j-i+1)
  f^{i-1}\bar f^jv_{\lambda,\bar\lambda}
  +j\bar\lambda f^i\bar f^{j-1}v_{\lambda,\bar\lambda},
\label{eq:loc-e}\\
\bar e(f^i\bar f^jv_{\lambda,\bar\lambda})
&=i\bar\lambda f^{i-1}\bar f^jv_{\lambda,\bar\lambda}
 -i(i-1)f^{i-2}\bar f^{j+1}v_{\lambda,\bar\lambda}.
\label{eq:loc-bare}
\end{align}
These formulas are valid for arbitrary
$\lambda,\bar\lambda\in\mathbb C$.
\end{proposition}

\begin{proof}
The first four identities follow directly from the commutation
relations. In particular,
\[
[\bar h,f^i]=-2i f^{i-1}\bar f
\qquad (i\in\mathbb Z),
\]
which gives \eqref{eq:loc-barh}.

For the action of $e$, the commutation relations imply
\[
[e,f^i]=i f^{i-1}(h-i+1),
\qquad
[e,\bar f^j]=j\bar f^{j-1}\bar h.
\]
These identities hold for all integer exponents in the
localization. Hence
\[
\begin{aligned}
e f^i\bar f^jv_{\lambda,\bar\lambda}
&=[e,f^i]\bar f^jv_{\lambda,\bar\lambda}
  +f^i[e,\bar f^j]v_{\lambda,\bar\lambda}\\
&=i(\lambda-2j-i+1)
  f^{i-1}\bar f^jv_{\lambda,\bar\lambda}
  +j\bar\lambda f^i\bar f^{j-1}v_{\lambda,\bar\lambda},
\end{aligned}
\]
proving \eqref{eq:loc-e}.

Similarly, using $[\bar e,\bar f]=0$ and
$[\bar e,f]=\bar h$, one obtains
\[
[\bar e,f^i]
=i f^{i-1}\bar h-i(i-1)f^{i-2}\bar f
\qquad (i\in\mathbb Z).
\]
Since $\bar h$ commutes with $\bar f$, applying this identity
to $\bar f^jv_{\lambda,\bar\lambda}$  yields
\[
\begin{aligned}
\bar e f^i\bar f^jv_{\lambda,\bar\lambda}
&=[\bar e,f^i]\bar f^jv_{\lambda,\bar\lambda}\\
&=i\bar\lambda f^{i-1}\bar f^jv_{\lambda,\bar\lambda}
 -i(i-1)f^{i-2}\bar f^{j+1}v_{\lambda,\bar\lambda}.
\end{aligned}
\]
This proves \eqref{eq:loc-bare} and completes the proof.
\end{proof}

\section{The localized category $\mathcal R$}

We regard $U_F$ as the Ore localization of $U=U(\mathfrak g)$
defined in Definition~\ref{def:ore-localization-UF}. For
$\lambda,\bar\lambda\in\mathbb C$, let
$\Delta_F(\lambda,\bar\lambda)$ be the localized Verma module
from Definition~\ref{def:localized-Verma}.

\begin{definition}\label{def:localized-category}
Let $\mathcal R$ be the smallest full subcategory of
$U_F$-Mod satisfying the following conditions:
\begin{enumerate}
\item $\Delta_F(\lambda,\bar\lambda)\in\mathcal R$ for all
$\lambda,\bar\lambda\in\mathbb C$;
\item $\mathcal R$ is closed under submodules and quotient
modules;
\item $\mathcal R$ is closed under finite direct sums;
\item $\mathcal R$ is closed under extensions: whenever
\[
0\longrightarrow M'\longrightarrow M
\longrightarrow M''\longrightarrow0
\]
is a short exact sequence of $U_F$-modules with
$M',M''\in\mathcal R$, one has $M\in\mathcal R$.
\end{enumerate}
We call $\mathcal R$ the localized category generated by
the localized Verma modules.
\end{definition}

\begin{remark}\label{rem:localized-category-status}
The definition above gives a full subcategory of
$U_F\text{-}\mathrm{Mod}$. Proposition~\ref{prop:finite-length-description-R}
below will identify it intrinsically as the finite-length Serre
subcategory generated by the localized Verma modules. We shall
therefore refer to $\mathcal R$ simply as the localized category.

Every object of $\mathcal R$ is a $U_F$-module. Consequently,
the actions of $f$ and $\bar f$ on every object of
$\mathcal R$ are invertible.
\end{remark}



\begin{proposition}\label{prop:localized-category-abelian}
The category $\mathcal R$ defined in
Definition~\ref{def:localized-category} is an
abelian category. Its kernels, cokernels, and exact sequences
are those inherited from $U_F$-Mod.
\end{proposition}

\begin{proof}
The category $\mathcal R$ is a full subcategory of
$U_F$-Mod and is closed under finite direct sums,
submodules, and quotient modules.

Let $\varphi:M\to N$ be a morphism in $\mathcal R$.
Since $\mathcal R$ is full, $\varphi$ is a $U_F$-module
homomorphism. Its kernel is a submodule of $M$, and hence
belongs to $\mathcal R$. Its cokernel is a quotient of
$N$, and hence also belongs to $\mathcal R$.

The category $\mathcal R$ is additive, since it is closed
under finite direct sums and contains the zero module.
The canonical isomorphism between the coimage and image
of $\varphi$ holds in $U_F$-Mod and therefore in
$\mathcal R$, which is full. Thus $\mathcal R$ is abelian.

Since kernels and cokernels are computed in $U_F$-Mod,
the exact sequences in $\mathcal R$ are precisely those
sequences that are exact as sequences of $U_F$-modules.
\end{proof}

\subsection{Simplicity of localized Verma modules}

\begin{theorem}\label{thm:localized-Verma-simple}
For all $\lambda,\bar\lambda\in\mathbb C$, the localized
Verma module $\Delta_F(\lambda,\bar\lambda)$ is simple as
a $U_F$-module. Equivalently, its only $U_F$-submodules
are $0$ and $\Delta_F(\lambda,\bar\lambda)$.
\end{theorem}

\begin{proof}
Put
\[
A=\mathbb C[f^{\pm1},\bar f^{\pm1}],
\qquad
t=f\bar f^{-1}.
\]
By Proposition~\ref{prop:PBW-basis-injectivity-localiz},
the vectors $f^i\bar f^{\,j}v_{\lambda,\bar\lambda}$,
$i,j\in\mathbb Z$, form a $\mathbb C$-basis. Since $A$
is the Laurent polynomial algebra in $f$ and $\bar f$, this
means precisely that every vector has a unique expression
$a v_{\lambda,\bar\lambda}$ with $a\in A$. Equivalently,
the map
\[
A\longrightarrow\Delta_F(\lambda,\bar\lambda),
\qquad a\longmapsto a v_{\lambda,\bar\lambda},
\]
is an isomorphism of $A$-modules. This is what is meant by
saying that the localized Verma module is free of rank one
over $A$.

Let $M$ be a nonzero $U_F$-submodule of
$\Delta_F(\lambda,\bar\lambda)$. The action of $h$ is
diagonal and is given by
\begin{equation}
h(f^i\bar f^{\,j}v_{\lambda,\bar\lambda})
=(\lambda-2i-2j)f^i\bar f^{\,j}v_{\lambda,\bar\lambda}.
\label{eq:h-action-localized-Verma}
\end{equation}
Since every vector is a finite sum of weight vectors,
polynomial projections in $h$ show that $M$ contains
a nonzero weight vector $u$.

Thus, for some $N\in\mathbb Z$,
\[
u=\sum_{i\in S}c_i
 f^i\bar f^{\,N-i}v_{\lambda,\bar\lambda}
=\bar f^{\,N}q(t)v_{\lambda,\bar\lambda},
\]
where $S\subset\mathbb Z$ is finite and
$q(t)=\sum_{i\in S}c_i t^i$ is a nonzero Laurent
polynomial.

Since $\bar f$ is invertible in $U_F$ and $M$ is a
$U_F$-submodule, we obtain
\[
q(t)v_{\lambda,\bar\lambda}\in M.
\]
Multiplying by a suitable integral power of the invertible
element $t$, we may assume that $q(t)$ is a nonzero
polynomial in $t$.

The commutation relations give
\[
[\bar h,t]=-2.
\]
Consequently, for every polynomial $q(t)$,
\[
\bar h\,q(t)v_{\lambda,\bar\lambda}
=\bar\lambda q(t)v_{\lambda,\bar\lambda}
 -2q'(t)v_{\lambda,\bar\lambda}.
\]
Because $M$ is stable under $\bar h$, it follows that
\[
q'(t)v_{\lambda,\bar\lambda}\in M.
\]
Repeating this argument, we obtain
\[
q^{(k)}(t)v_{\lambda,\bar\lambda}\in M
\qquad(k\geq0).
\]
For $k=\deg q$, the derivative $q^{(k)}$ is a nonzero
constant. Hence $v_{\lambda,\bar\lambda}\in M$.

The vector $v_{\lambda,\bar\lambda}$ generates
$\Delta_F(\lambda,\bar\lambda)$ as a $U_F$-module.
Therefore
\[
M=\Delta_F(\lambda,\bar\lambda),
\]
which proves the theorem.
\end{proof}

\begin{corollary}\label{cor:localized-Verma-subquotients}
For every $\lambda,\bar\lambda\in\mathbb C$, every
subquotient of $\Delta_F(\lambda,\bar\lambda)$ is either
zero or isomorphic to $\Delta_F(\lambda,\bar\lambda)$.
In particular, the generating localized Verma modules
in Definition~\ref{def:localized-category}
are simple objects of $\mathcal R$.
\end{corollary}

\begin{proof}
The first assertion follows from
Theorem~\ref{thm:localized-Verma-simple}.
The second follows because each localized Verma module
belongs to $\mathcal R$ by definition and has no nonzero
proper $U_F$-submodules.
\end{proof}


\begin{proposition}\label{prop:isomorphism-localized-Verma}
Let $\lambda,\bar\lambda,\lambda',\bar\lambda'\in\mathbb C$.
Then
\[
\Delta_F(\lambda,\bar\lambda)
\cong
\Delta_F(\lambda',\bar\lambda')
\]
as $U_F$-modules if and only if one of the following
conditions holds:
\begin{enumerate}
\item $\bar\lambda=\bar\lambda'\ne0$ and $\lambda=\lambda'$;
\item $\bar\lambda=\bar\lambda'=0$ and
      $\lambda-\lambda'\in2\mathbb Z$.
\end{enumerate}
\end{proposition}

\begin{proof}
Write $v=v_{\lambda,\bar\lambda}$ and
$v'=v_{\lambda',\bar\lambda'}$ for the respective
generating vectors. Suppose that
\[
\varphi:\Delta_F(\lambda,\bar\lambda)
\longrightarrow
\Delta_F(\lambda',\bar\lambda')
\]
is an isomorphism, and put $w=\varphi(v)$.
Since
\[
ev=\bar e v=0,\qquad
hv=\lambda v,\qquad
\bar h v=\bar\lambda v,
\]
the vector $w$ satisfies
\[
ew=\bar e w=0,\qquad
hw=\lambda w,\qquad
\bar h w=\bar\lambda w.
\]

By Proposition~\ref{prop:PBW-basis-injectivity-localiz},
the vectors $f^i\bar f^{\,j}v'$ with $i,j\in\mathbb Z$
form a basis of the target module. Formula
\eqref{eq:h-action-localized-Verma}, applied with parameters
$(\lambda',\bar\lambda')$, shows that the corresponding
$h$-eigenvalues are $\lambda'-2(i+j)$. Consequently, the
$h$-eigenspace of eigenvalue $\lambda$ is zero unless
\[
N=\frac{\lambda'-\lambda}{2}\in\mathbb Z.
\]
If $N\in\mathbb Z$, every vector in this eigenspace
has the form
\[
w=\bar f^{\,N}q(t)v',
\qquad
t=f\bar f^{-1},
\]
for a Laurent polynomial $q(t)\in\mathbb C[t,t^{-1}]$.
Since $\varphi$ is an isomorphism, $w\ne0$, so $q\ne0$.

The commutation relations give
\[
\bar h\bigl(\bar f^{\,N}q(t)v'\bigr)
=
\bar f^{\,N}
\bigl(\bar\lambda' q(t)-2q'(t)\bigr)v'.
\]
Consequently, $\bar h w=\bar\lambda w$ implies
\[
2q'(t)=(\bar\lambda'-\bar\lambda)q(t).
\]
A nonzero Laurent polynomial cannot satisfy
$q'=c q$ for a nonzero constant $c$. If $c=0$, it
must be constant. Hence
\[
\bar\lambda=\bar\lambda',
\qquad q(t)=c_0\in\mathbb C^\times.
\]
It follows that
\[
w=c_0\bar f^{\,N}v'.
\]

Using the action formulas in
Proposition~\ref{prop:action-of-generators}, we obtain
\[
e(\bar f^{\,N}v')
=N\bar\lambda'\bar f^{\,N-1}v'.
\]
Since $ew=0$, we conclude that
\[
N\bar\lambda'=0.
\]
Thus either $\bar\lambda' \ne0$ and $N=0$, or
$\bar\lambda' =0$. In the first case,
$\lambda=\lambda'$ and
$\bar\lambda=\bar\lambda'\ne0$. In the second case,
$\bar\lambda=\bar\lambda'=0$ and
$\lambda'-\lambda=2N\in2\mathbb Z$.

Conversely, if $\lambda=\lambda'$ and
$\bar\lambda=\bar\lambda'$, the modules are identical.
If $\bar\lambda=\bar\lambda'=0$ and
$\lambda'-\lambda=2N$ for some $N\in\mathbb Z$, then
$\bar f^{\,N}v'$ satisfies
\[
e(\bar f^{\,N}v')=
\bar e(\bar f^{\,N}v')=0,
\]
\[
h(\bar f^{\,N}v')=\lambda\bar f^{\,N}v',
\qquad
\bar h(\bar f^{\,N}v')=0.
\]
It therefore defines a $U_F$-module homomorphism
\[
\Delta_F(\lambda,0)\longrightarrow
\Delta_F(\lambda',0),
\qquad
v\longmapsto\bar f^{\,N}v'.
\]
Since $\bar f$ is invertible, the image of this map
contains a cyclic generator of the target. The map is
therefore surjective. Both modules are simple by
Theorem~\ref{thm:localized-Verma-simple}, so the map
is an isomorphism.
\end{proof}

\begin{corollary}\label{cor:simple-objects-localized-category}
Every simple object of $\mathcal R$ is isomorphic to
a localized Verma module. The isomorphism classes of
these simple objects are parametrized by
\[
\{(\lambda,\bar\lambda)\in\mathbb C^2:
                 \bar\lambda\ne0\}
\ \sqcup\
\bigl(\mathbb C/2\mathbb Z\bigr),
\]
where the second set corresponds to $\bar\lambda=0$.
\end{corollary}

\begin{proof}
By Definition~\ref{def:localized-category},
every object of $\mathcal R$ is obtained from finitely
many localized Verma modules by taking finite direct
sums, subquotients, and extensions. Since the localized
Verma modules are simple, every such object has finite
length, and its simple composition factors are among
the localized Verma modules. The classification of
their isomorphism classes follows from
Proposition~\ref{prop:isomorphism-localized-Verma}.
\end{proof}

The proposition~\ref{prop:isomorphism-localized-Verma} identifies the simple objects of the localized category $\mathcal R$. Another structural question is whether the groups $\operatorname{Ext}_{\mathcal R}^1(\Delta_F(\lambda,\bar\lambda),\Delta_F(\lambda',\bar\lambda'))$ can be nonzero.


%
%


\begin{theorem}\label{thm:Ext1-localized-Verma}
Let
\[
S=\Delta_F(\lambda,\bar\lambda),
\qquad
S'=\Delta_F(\lambda',\bar\lambda').
\]
Then there is a natural isomorphism
\[
\operatorname{Ext}^1_{\mathcal R}(S,S')
\cong
\operatorname{Ext}^1_{U_F\text{-}\mathrm{Mod}}(S,S'),
\]
where extensions are understood in the Yoneda sense\footnote{An extension of $S$ by $S'$ is a short exact
sequence
\[
0\longrightarrow S'\longrightarrow E
\longrightarrow S\longrightarrow 0.
\]
Two such sequences are equivalent if there is a
module homomorphism between their middle terms making
the natural diagram commute and inducing the identity
on $S'$ and $S$. The set of equivalence classes is
denoted by $\operatorname{Ext}^1(S,S')$ and is called
the set of Yoneda extension classes. Its zero element
is represented by the split sequence
$E\cong S'\oplus S$. Thus
$\operatorname{Ext}^1(S,S')=0$ means that every such
extension splits.}.

Consequently, calculating
$\operatorname{Ext}^1_{\mathcal R}(S,S')$
is equivalent to classifying short exact sequences of
$U_F$-modules
\[
0\longrightarrow S'
\longrightarrow E
\longrightarrow S
\longrightarrow 0
\]
up to equivalence.
\end{theorem}

\begin{proof}
By definition, $\mathcal R$ is a full subcategory of
$U_F\text{-}\mathrm{Mod}$ and is closed under extensions.
Hence every short exact sequence of $U_F$-modules
with end terms $S'$ and $S$ has its middle term in
$\mathcal R$.

Conversely, since $\mathcal R$ is full, a morphism
between two such extensions in $\mathcal R$ is also
a morphism of $U_F$-modules, and conversely.
Thus the equivalence relation on extensions is the
same in both categories. The resulting map on
Yoneda extension classes is bijective.
\end{proof}

\begin{theorem}\label{thm:Ext1-different-h-cosets}
Let
\[
S=\Delta_F(\lambda,\bar\lambda),
\qquad
S'=\Delta_F(\lambda',\bar\lambda').
\]
If
\[
\lambda-\lambda'\notin 2\mathbb Z,
\]
then
\[
\operatorname{Ext}^1_{\mathcal R}(S,S')=0.
\]
More generally, if $\mathcal C$ is any full subcategory
of $U_F\text{-}\mathrm{Mod}$ containing $S,S'$ and closed
under extensions, then
\[
\operatorname{Ext}^1_{\mathcal C}(S,S')
\cong
\operatorname{Ext}^1_{U_F\text{-}\mathrm{Mod}}(S,S')
=0.
\]
\end{theorem}

\begin{proof}
Consider an extension of $U_F$-modules
\[
0\longrightarrow S'
\longrightarrow E
\overset{\pi}{\longrightarrow} S
\longrightarrow 0.
\]
The $h$-weight supports of the end terms are contained in
\[
\lambda'+2\mathbb Z
\qquad\text{and}\qquad
\lambda+2\mathbb Z,
\]
respectively. By hypothesis, these two cosets are disjoint.

Since $h$ acts diagonally on $S$ and $S'$, it acts
diagonalizably on $E$ as well. Indeed, if $u\in E$ maps
to an $h$-eigenvector of eigenvalue $\mu$, then
$(h-\mu)u\in S'$. The operator $h-\mu$ is invertible
on $S'$, because $\mu$ is not an $h$-weight of $S'$.
Subtracting a suitable vector of $S'$ from $u$ therefore
produces an $h$-eigenvector lifting $\pi(u)$.

It follows that $E$ is the direct sum of its $h$-weight
spaces. For each coset $\Gamma\in\mathbb C/2\mathbb Z$,
put
\[
E_\Gamma=\bigoplus_{\mu\in\Gamma}E_\mu.
\]
Every generator of the Takiff algebra changes the
$h$-weight by $0$ or by an element of $2\mathbb Z$.
The same is true of $f^{-1}$ and $\bar f^{-1}$.
Hence every $E_\Gamma$ is a $U_F$-submodule.

The disjointness of the two weight cosets now gives
\[
E_{\lambda+2\mathbb Z}\cong S,
\qquad
E_{\lambda'+2\mathbb Z}\cong S',
\]
and
\[
E=E_{\lambda+2\mathbb Z}
  \oplus E_{\lambda'+2\mathbb Z}.
\]
Thus the given extension splits.

Finally, since $\mathcal R$ is full in
$U_F\text{-}\mathrm{Mod}$ and closed under extensions,
every extension with end terms in $\mathcal R$ has its
middle term in $\mathcal R$, and equivalences of
extensions agree in both categories. This proves the
asserted comparison and the vanishing.
\end{proof}

\subsection{A differential-operator description and the complete $\operatorname{Ext}^1$ classification}\label{subsec:complete-Ext1-classification}

We now calculate the extension groups left open above. The key point is that, after the Ore localization, the algebra splits as a tensor product of an algebra of differential operators and a polynomial algebra generated by two central elements.

Put
\[
 x=f,\qquad y=\bar f,\qquad
 A=\mathbb C[x^{\pm1},y^{\pm1}],\qquad t=xy^{-1},
\]
and define derivations of $A$ by
\[
 D=x\frac{\partial}{\partial x}+y\frac{\partial}{\partial y},
 \qquad Y=y\frac{\partial}{\partial x}.
\]
They commute, and in the coordinates $(t,y)$ they are
\[
 D=y\frac{\partial}{\partial y},\qquad
 Y=\frac{\partial}{\partial t}.
\]

\begin{proposition}\label{prop:localized-algebra-as-differential-operators}
The elements
\[
 Z_0=\frac12\bar h^2+2\bar e\bar f,
 \qquad
 Z_1=\frac12(h\bar h+\bar h h)
       +e\bar f+\bar f e+f\bar e+\bar e f
\]
are central in $U_F$, and there is an isomorphism of algebras
\[
 U_F\cong \mathcal D(A)\otimes_{\mathbb C}\mathbb C[z_0,z_1],
 \qquad z_i\longmapsto Z_i,
\]
where $\mathcal D(A)$ is the algebra of algebraic differential operators on $A$. Under this isomorphism, the subalgebra generated by $f^{\pm1},\bar f^{\pm1},h,\bar h$ is $\mathcal D(A)$, with
\[
 f=x,\quad \bar f=y,\quad h=-2D,\quad \bar h=-2Y.
\]
\end{proposition}

\begin{proof}
Write $k=\bar h$ and $q=\bar e$. The defining relations give
\[
 Z_0=\frac12k^2+2qy,
 \qquad
 Z_1=\frac12(hk+kh)+2ye+2xq+2k.
\]
A direct commutator calculation shows that both elements commute with all six generators. For example,
\[
 [e,Z_0]=-qk-kq+2qk=0,
 \qquad [f,Z_0]=yk+ky-2ky=0,
\]
and
\[
 [e,Z_1]=-(ek+hq+qh+ke)+(ek+ke)+(hq+qh)=0.
\]
The other commutators vanish in the same way, using the displayed defining relations.

The commutation relations among $x^{\pm1},y^{\pm1},h,k$ are precisely those of the differential operators $x,y,-2D,-2Y$. Since $D,Y$ form an $A$-basis of $\operatorname{Der}(A)$, these elements generate $\mathcal D(A)$.
Moreover, the preceding formulas can be solved for the remaining generators:
\[
 q=\frac12\left(Z_0-\frac12k^2\right)y^{-1},
 \qquad
 e=\frac12y^{-1}\left(Z_1-\frac12(hk+kh)-2xq-2k\right).
\]
Thus $U_F$ is generated by this differential-operator subalgebra and the two central elements. The PBW basis in Proposition~\ref{prop:PBW-basis-localized-algebra}, together with this invertible triangular change from $e,q$ to $Z_0,Z_1$, shows that the monomials
\[
 x^i y^j h^a k^b Z_0^r Z_1^s,
 \qquad i,j\in\mathbb Z,\quad a,b,r,s\in\mathbb Z_{\geq0},
\]
form a basis. Hence there are no further relations between the two factors, proving the isomorphism.
\end{proof}

For $b\in\mathbb C$, let $M(\lambda,b)$ be the left $\mathcal D(A)$-module whose underlying vector space is $A$, where $x,y$ act by multiplication and
\[
 h=\lambda-2D,\qquad \bar h=b-2Y.
\]
The central elements act on $\Delta_F(\lambda,b)$ by
\[
 Z_0\longmapsto \frac{b^2}{2},
 \qquad
 Z_1\longmapsto (\lambda+2)b.
\]
Indeed, these scalars follow by applying $Z_0,Z_1$ to the generating vector, and centrality then gives their action on the whole module. Consequently, under Proposition~\ref{prop:localized-algebra-as-differential-operators},
\[
 \Delta_F(\lambda,b)
 \cong M(\lambda,b)\otimes\mathbb C_{\chi(\lambda,b)},
 \qquad
 \chi(\lambda,b)=\left(\frac{b^2}{2},(\lambda+2)b\right),
\]
where $\mathbb C_{\chi(\lambda,b)}$ is the one-dimensional module for $\mathbb C[z_0,z_1]$ with the indicated central character.

For clarity, consider an arbitrary extension with submodule $S'=\Delta_F(\lambda',b')$ and quotient $S=\Delta_F(\lambda,b)$. Choose an $A$-linear splitting. Then the off-diagonal maps for $f,\bar f$ are zero, and those for $h,\bar h$ are multiplication by $H,K\in A$, respectively. Write $P,Q$ for the off-diagonal operators for $e,\bar e$, and $T_0,T_1$ for those for $Z_0,Z_1$. If the central characters agree, the tensor-product description shows that $T_0,T_1$ are $\mathcal D(A)$-module homomorphisms $M\to M'$. The expressions for $Z_0,Z_1$ above force
\[
 T_0=\frac12(k'K+Kk)+2Qy,
\]
\[
 T_1=\frac12(h'K+Hk+k'H+Kh)+2yP+2xQ+2K,
\]
where
\[
 h'=\lambda'-2D,\quad h=\lambda-2D,\quad
 k'=b'-2Y,\quad k=b-2Y.
\]
Thus $Q$ and then $P$ are uniquely determined by $H,K,T_0,T_1$; there are no further independent off-diagonal data for $e,\bar e$. This is the reduction of all six generator maps to the two differential-operator cocycle entries and the two central entries used below.

\begin{proposition}\label{prop:Ext1-differential-operator-part}
Let $M=M(\lambda,b)$ and $M'=M(\lambda',b')$, and put
\[
 \alpha=\lambda'-\lambda,\qquad \beta=b'-b.
\]
Then $\operatorname{Ext}^1_{\mathcal D(A)}(M,M')$ is the quotient
\[
 \frac{\left\{(H,K)\in A^2:
 (\alpha-2D)K-(\beta-2Y)H=0\right\}}
 {\left\{\bigl((\alpha-2D)R,(\beta-2Y)R\bigr):R\in A\right\}}.
\]
Moreover,
\[
 \operatorname{Hom}_{\mathcal D(A)}(M,M')\cong
 \begin{cases}
 \mathbb C, & \alpha\in2\mathbb Z\text{ and }\beta=0,\\
 0, & \text{otherwise}.
 \end{cases}
\]
In the first case, the homomorphisms are multiplication by scalar multiples of $y^{\alpha/2}$.
\end{proposition}

\begin{proof}
Every short exact sequence of $\mathcal D(A)$-modules with end terms $M',M$ splits as a sequence of $A$-modules, since the quotient $M\cong A$ is free of rank one over $A$. In such a splitting, $x,y$ act diagonally, while the off-diagonal parts of $h,\bar h$ are multiplication by some $H,K\in A$. The relations with $x,y$ are then automatic, and the remaining relation $[h,\bar h]=0$ is exactly
\[
 (\alpha-2D)K-(\beta-2Y)H=0.
\]
Changing the $A$-linear splitting by a map given by multiplication by $R\in A$ changes $(H,K)$ by
\[
 \bigl((\alpha-2D)R,(\beta-2Y)R\bigr).
\]
This proves the quotient description.

An $A$-linear map $M\to M'$ is multiplication by some $R\in A$, and it is a differential-operator homomorphism precisely when
\[
 (\alpha-2D)R=0,\qquad (\beta-2Y)R=0.
\]
Write $R=\sum_n y^n r_n(t)$ with $r_n(t)\in\mathbb C[t,t^{-1}]$. The first equation forces $\alpha=2n$ for a single integer $n$ and $R=y^n r(t)$. The second becomes $\beta r-2r'=0$. A nonzero Laurent polynomial solution exists precisely when $\beta=0$, in which case $r$ is constant. This proves the Hom assertion.
\end{proof}

\begin{proposition}\label{prop:Ext1-differential-operator-dimension}
With $M,M',\alpha,\beta$ as in Proposition~\ref{prop:Ext1-differential-operator-part},
\[
 \dim_{\mathbb C}\operatorname{Ext}^1_{\mathcal D(A)}(M,M')=
 \begin{cases}
 2, & \alpha\in2\mathbb Z,\ \beta=0,\\
 1, & \alpha\in2\mathbb Z,\ \beta\ne0,\\
 0, & \alpha\notin2\mathbb Z.
 \end{cases}
\]
If $\alpha=2n$, a representative for the one-dimensional summand present for every $\beta$ is $(H,K)=(0,y^n t^{-1})$. When $\beta=0$, a second independent representative is $(H,K)=(y^n,0)$.
\end{proposition}

\begin{proof}
Decompose
\[
 A=\bigoplus_{n\in\mathbb Z} y^n L,
 \qquad L=\mathbb C[t,t^{-1}].
\]
On $y^nL$, the operators $D,Y$ act as $n$ and $\partial_t$, respectively. Thus the cocycle complex in Proposition~\ref{prop:Ext1-differential-operator-part} is the direct sum over $n\in\mathbb Z$ of the complexes
\[
 L\xrightarrow{d_0}L^2\xrightarrow{d_1}L,
\]
where, writing $a_n=\alpha-2n$,
\[
 d_0(r)=(a_nr,\beta r-2r'),\qquad
 d_1(H,K)=a_nK-\beta H+2H'.
\]
If $a_n\ne0$, every cocycle is a coboundary: given $d_1(H,K)=0$, take $r=H/a_n$ to obtain $d_0(r)=(H,K)$. Hence only a degree $n$ with $\alpha=2n$ can contribute.

For this degree, the cocycle condition is $2H'=\beta H$, while coboundaries have the form
\[
 (H,K)=(0,\beta r-2r'),\qquad r\in L.
\]
If $\beta=0$, the solutions of $2H'=0$ are the constants. If $\beta\ne0$, the equation $2H'=\beta H$ has no nonzero Laurent-polynomial solution, since the highest power of $t$ in $H'$ is strictly lower than that in $H$. In both cases, the quotient
\[
 L/(\beta-2\partial_t)L
\]
is one-dimensional, represented by $t^{-1}$. For $\beta=0$ this follows because the image of $\partial_t$ consists exactly of Laurent polynomials with zero coefficient of $t^{-1}$. For $\beta\ne0$, the relations
\[
 \beta[t^m]=2m[t^{m-1}]
 \quad\text{in }L/(\beta-2\partial_t)L
\]
show that all classes are multiples of $[t^{-1}]$: the classes of $1,t,t^2,\ldots$ vanish and every negative-power class is a multiple of $[t^{-1}]$. This class is nonzero, because if $r$ has a negative lowest power then $(\beta-2\partial_t)r$ has a nonzero term of still lower degree, while if $r$ has no negative powers its image has no negative powers. The stated dimensions and representatives follow.
\end{proof}

\begin{theorem}\label{thm:complete-Ext1-classification}
Let
\[
 S=\Delta_F(\lambda,\bar\lambda),\qquad
 S'=\Delta_F(\lambda',\bar\lambda').
\]
Then
\[
 \operatorname{Ext}^1_{\mathcal R}(S,S')\cong
 \begin{cases}
 \mathbb C^4, & S\cong S',\\[1mm]
 \mathbb C, &
 \bar\lambda'=-\bar\lambda\ne0,\quad
 \lambda'=-\lambda-4,\quad \lambda+2\in\mathbb Z,\\[1mm]
 0, & \text{otherwise}.
 \end{cases}
\]
In particular,
\[
 \dim_{\mathbb C}\operatorname{Ext}^1_{\mathcal R}
 \bigl(\Delta_F(\lambda,\bar\lambda),
       \Delta_F(\lambda,\bar\lambda)\bigr)=4
\]
for every $\lambda,\bar\lambda\in\mathbb C$.
\end{theorem}

\begin{proof}
By Theorem~\ref{thm:Ext1-localized-Verma}, it suffices to calculate extensions as $U_F$-modules. Write
\[
 \chi=\left(\frac{\bar\lambda^2}{2},(\lambda+2)\bar\lambda\right),
 \qquad
 \chi'=\left(\frac{(\bar\lambda')^2}{2},
                    (\lambda'+2)\bar\lambda'\right).
\]
If $\chi\ne\chi'$, at least one of the central elements $Z_0,Z_1$ acts on $S,S'$ by different scalars. Any extension then splits: the corresponding central operator on the middle term has two distinct eigenvalues and its eigenspace decomposition is a decomposition into $U_F$-submodules. Hence the Ext group vanishes.

Suppose that $\chi=\chi'$. Since $U_F\cong\mathcal D(A)\otimes\mathbb C[z_0,z_1]$, an extension is determined by (i) an extension of the corresponding $\mathcal D(A)$-modules and (ii) the off-diagonal actions of $z_0,z_1$. Each of the latter is a $\mathcal D(A)$-homomorphism $M\to M'$. Because the central characters agree, these two off-diagonal maps are unchanged by a change of splitting. Conversely, any such pair of homomorphisms can be combined independently with a $\mathcal D(A)$-extension. Therefore
\[
 \operatorname{Ext}^1_{U_F}(S,S')\cong
 \operatorname{Ext}^1_{\mathcal D(A)}(M,M')
 \oplus
 \operatorname{Hom}_{\mathcal D(A)}(M,M')^{\oplus2}.
\]

Put $\alpha=\lambda'-\lambda$ and $\beta=\bar\lambda'-\bar\lambda$. Propositions~\ref{prop:Ext1-differential-operator-part} and~\ref{prop:Ext1-differential-operator-dimension} show that the first summand vanishes unless $\alpha\in2\mathbb Z$, and has dimension $2$ if $\alpha\in2\mathbb Z$ and $\beta=0$, and dimension $1$ if $\alpha\in2\mathbb Z$ and $\beta\ne0$. The second summand has dimension $2$ if $\alpha\in2\mathbb Z$ and $\beta=0$, and is zero otherwise.

It remains to translate these conditions using $\chi=\chi'$. If $\alpha\in2\mathbb Z$ and $\beta=0$, then $\bar\lambda'=\bar\lambda$. Equality of the second central characters gives $\bar\lambda(\lambda'-\lambda)=0$. Thus either $\bar\lambda\ne0$ and $\lambda'=\lambda$, or $\bar\lambda=\bar\lambda'=0$ and $\lambda-\lambda'\in2\mathbb Z$. In either case $S\cong S'$ by Proposition~\ref{prop:isomorphism-localized-Verma}; the dimension is $2+2=4$.

If $\alpha\in2\mathbb Z$ and $\beta\ne0$, equality of the first central characters implies $\bar\lambda'=-\bar\lambda\ne0$, and equality of the second gives $\lambda'=-\lambda-4$. The condition $\alpha\in2\mathbb Z$ is then equivalent to $\lambda+2\in\mathbb Z$. In exactly this case the Hom summand vanishes and the differential-operator Ext summand has dimension one. All other cases give zero. This proves the theorem.
\end{proof}


\subsection{An intrinsic description of the category $\mathcal R$}

Let $\mathcal S$ denote the set of isomorphism classes of modules
$\Delta_F(\lambda,\bar\lambda)$, where $\lambda,\bar\lambda\in\mathbb C$.

\begin{proposition}\label{prop:finite-length-description-R}
The category $\mathcal R$ defined in
Definition~\ref{def:localized-category} consists precisely
of all finite-length $U_F$-modules whose composition factors belong
to $\mathcal S$. In particular, $\mathcal R$ is a Serre subcategory
of $U_F\text{-}\mathrm{Mod}$.
\end{proposition}

\begin{proof}
Let $\mathcal C$ be the full subcategory of $U_F\text{-}\mathrm{Mod}$
consisting of finite-length modules all of whose composition factors
belong to $\mathcal S$. It is closed under submodules, quotients,
finite direct sums, and extensions. It contains every localized Verma
module. By the minimality in Definition~\ref{def:localized-category},
we have $\mathcal R\subseteq\mathcal C$.

Conversely, let $M\in\mathcal C$. We argue by induction on its
composition length. The assertion is clear if $M=0$. If $M\ne0$,
choose a simple submodule $S\subset M$. By assumption, $S$ is
isomorphic to a member of $\mathcal S$, so $S\in\mathcal R$.
The quotient $M/S$ has smaller length and all its composition factors
belong to $\mathcal S$. By induction, $M/S\in\mathcal R$. Closure
under extensions now gives $M\in\mathcal R$.
Thus $\mathcal C\subseteq\mathcal R$.

The asserted description follows. Closure under subobjects, quotients,
and extensions is precisely the Serre property.
\end{proof}

\begin{remark}\label{rem:other-simple-UF-modules}
There are simple $U_F$-modules other than the localized Verma
modules, but they do not belong to $\mathcal R$. In particular,
Proposition~\ref{prop:finite-length-description-R} implies that
the simple objects of $\mathcal R$ are exactly the modules in
$\mathcal S$; the example below illustrates that $\mathcal R$ is
a proper Serre subcategory of the category of finite-length
$U_F$-modules.

Use the description
\[
 U_F\cong\mathcal D(A)\otimes_{\mathbb C}\mathbb C[z_0,z_1]
\]
from Proposition~\ref{prop:localized-algebra-as-differential-operators},
and write $x=f$, $y=\bar f$. The derivations
$\partial_x,\partial_y$ belong to $\mathcal D(A)$. Let
\[
 \delta_{(1,1)}=
 \mathcal D(A)\big/\bigl(
 \mathcal D(A)(x-1)+\mathcal D(A)(y-1)\bigr),
\]
viewed as a left $\mathcal D(A)$-module, and denote the class of
$1$ by $\delta$. As a vector space it has basis
\[
 \{\partial_x^i\partial_y^j\delta:i,j\geq0\}.
\]
If $u,v$ denote the variables corresponding to
$\partial_x,\partial_y$, respectively, then this module can be
identified with $\mathbb C[u,v]$, with $\partial_x,\partial_y$
acting by multiplication by $u,v$, while $x,y$ act by
$1-\partial_u,1-\partial_v$. These formulas also show that $x$
and $y$ act invertibly. The module is simple: any nonzero
polynomial can be differentiated by a suitable product of
$1-x=\partial_u$ and $1-y=\partial_v$ to obtain a nonzero
constant, and the constant vector generates the whole module under
$\partial_x,\partial_y$.

For any $(c_0,c_1)\in\mathbb C^2$, let $\mathbb C_{(c_0,c_1)}$
be the one-dimensional $\mathbb C[z_0,z_1]$-module on which
$z_i$ acts by $c_i$. Then
\[
 L_{(1,1);(c_0,c_1)}
 =\delta_{(1,1)}\otimes\mathbb C_{(c_0,c_1)}
\]
is a simple $U_F$-module.

It is not isomorphic to any localized Verma module. Indeed,
$(x-1)\delta=0$, so its underlying $A$-module has nonzero
$A$-torsion, whereas every localized Verma module is free of rank
one over $A$, by Proposition~\ref{prop:PBW-basis-injectivity-localiz}.
Consequently $L_{(1,1);(c_0,c_1)}$ is a simple $U_F$-module which
does not belong to $\mathcal R$.
\end{remark}

\begin{remark}\label{rem:R-localized-category}
Proposition~\ref{prop:finite-length-description-R} identifies
$\mathcal R$ intrinsically as the finite-length Serre subcategory
of $U_F\text{-}\mathrm{Mod}$ whose simple objects are the localized
Verma modules. We shall refer to $\mathcal R$ simply as the
\emph{localized category}.
\end{remark}

\begin{remark}\label{rem:weight-module-comparison}
The category $\mathcal R$ should be distinguished from the usual
categories of weight modules for reductive Lie algebras in which
weight spaces are required to be finite-dimensional. For
$S=\Delta_F(\lambda,\bar\lambda)$ and every $N\in\mathbb Z$, the
$h$-eigenspace of eigenvalue $\lambda-2N$ is
\[
S_{\lambda-2N}
=\bigoplus_{i\in\mathbb Z}
\mathbb C f^i\bar f^{\,N-i}v_{\lambda,\bar\lambda},
\]
which is infinite-dimensional. Moreover, on this space
$\bar h$ acts, in the coordinate $t=f\bar f^{-1}$, as
$\bar\lambda-2\partial_t$. This action is not locally finite on
$\mathbb C[t,t^{-1}]$, since repeated derivatives of $t^{-1}$ do
not vanish. Thus the weight-space and local-finiteness properties
of the localized category differ from those in the standard
finite-weight-space setting.
\end{remark}

\subsection{Loewy structure of extensions of simple objects}

For a finite-length module $M$, we write $\operatorname{soc}M$ for
its socle, $\operatorname{rad}M$ for its radical, and
$\operatorname{top}M=M/\operatorname{rad}M$ for its top.

\begin{lemma}\label{lem:nonsplit-extension-length-two}
Let $S,S'$ be simple objects of $\mathcal R$, and consider a
nonsplit short exact sequence
\[
0\longrightarrow S'\longrightarrow E\longrightarrow S
\longrightarrow0.
\]
Then $E$ is uniserial of composition length two, and
\[
\operatorname{soc}E=\operatorname{rad}E\cong S',
\qquad
\operatorname{top}E\cong S.
\]
In particular, its Loewy diagram is
\[
\begin{array}{c}
S\\[-1mm]
\hline
S'.
\end{array}
\]
\end{lemma}

\begin{proof}
Identify $S'$ with its image in $E$, and let $\pi:E\to S$ be the
quotient map. If $N$ is a submodule of $E$, then $N\cap S'$ is either
$0$ or $S'$, and $\pi(N)$ is either $0$ or $S$.

If $\pi(N)=0$, then $N\subseteq S'$, so $N=0$ or $N=S'$. If
$\pi(N)=S$ and $N\cap S'=0$, then the restriction
$\pi|_N:N\to S$ is an isomorphism, and its inverse gives a section
of $\pi$, contrary to the nonsplitting assumption. Hence in this
case $N\cap S'=S'$, so $N$ contains $S'$ and maps onto $S$; therefore
$N=E$.

Thus the only submodules of $E$ are $0,S',E$. This proves that $E$
is uniserial and gives the asserted socle, radical, and top.
\end{proof}

\begin{lemma}\label{lem:endomorphisms-localized-simple}
For every $\lambda,\bar\lambda\in\mathbb C$,
\[
\operatorname{End}_{U_F}\bigl(\Delta_F(\lambda,\bar\lambda)\bigr)
=\mathbb C.
\]
\end{lemma}

\begin{proof}
Put $A=\mathbb C[x^{\pm1},y^{\pm1}]$, with $x=f$ and
$y=\bar f$. Under the differential-operator description in
Proposition~\ref{prop:localized-algebra-as-differential-operators},
the restriction of $\Delta_F(\lambda,\bar\lambda)$ to
$\mathcal D(A)$ is the module $M(\lambda,\bar\lambda)$ whose
underlying $A$-module is $A$ itself. Any $U_F$-endomorphism is in
particular $A$-linear, and hence is multiplication by some $r\in A$.
Commuting with
\[
h=\lambda-2D,\qquad \bar h=\bar\lambda-2Y
\]
forces $D(r)=Y(r)=0$. In the coordinates $t=xy^{-1}$ and $y$, we
have $D=y\partial_y$ and $Y=\partial_t$. Their common kernel in
$A=\mathbb C[t^{\pm1},y^{\pm1}]$ is $\mathbb C$. Conversely,
scalar multiplications are module endomorphisms.
\end{proof}

\begin{theorem}\label{thm:indecomposables-length-two}
The indecomposable objects of $\mathcal R$ of composition length at
most two are as follows.
\begin{enumerate}
\item Every simple object $S$.
\item For every simple object $S$, the nonsplit self-extensions
\[
0\longrightarrow S\longrightarrow E\longrightarrow S
\longrightarrow0.
\]
Their extension classes form
$\operatorname{Ext}^1_{\mathcal R}(S,S)\cong\mathbb C^4$;
up to isomorphism of the middle term, the nonsplit objects are
parametrized by
\[
\mathbb P\bigl(\operatorname{Ext}^1_{\mathcal R}(S,S)\bigr)
\cong\mathbb P^3.
\]
Every such object has Loewy diagram $\begin{array}{c}S\\\hline S\end{array}$.

\item Let $S=\Delta_F(\lambda,\bar\lambda)$ and
$S'=\Delta_F(\lambda',\bar\lambda')$ be nonisomorphic simple
objects. A nonsplit extension with quotient $S$ and submodule $S'$
exists if and only if
\[
\bar\lambda'=-\bar\lambda\ne0,
\qquad
\lambda'=-\lambda-4,
\qquad
\lambda+2\in\mathbb Z.
\]
In this case the corresponding extension space is one-dimensional,
so there is exactly one such nonsplit middle term up to isomorphism;
its Loewy diagram is $\begin{array}{c}S\\\hline S'\end{array}$.
The same assertion holds with $S$ and $S'$ interchanged, giving the
oppositely oriented diagram as a second, nonisomorphic module.
\end{enumerate}
In particular, every indecomposable object of composition length two
is uniserial and is listed above.
\end{theorem}

\begin{proof}
By Lemma~\ref{lem:nonsplit-extension-length-two}, every nonsplit
extension of two simple objects is uniserial of length two. Conversely,
every indecomposable module of length two is a nonsplit extension of
its simple socle by its simple top.

The dimensions and the criterion for nonvanishing of the extension
spaces are exactly those of
Theorem~\ref{thm:complete-Ext1-classification}. It remains to justify
the assertions about isomorphism classes of middle terms.

By Lemma~\ref{lem:endomorphisms-localized-simple}, the automorphism
group of every simple object in $\mathcal R$ is $\mathbb C^\times$.
For a fixed pair of end terms, changing their identifications acts
on the extension space by multiplication by a nonzero scalar. Since
a nonsplit length-two module has a unique simple submodule and a
unique simple quotient, an isomorphism of middle terms necessarily
induces automorphisms of these two end terms. Hence two nonzero
extension classes give isomorphic middle terms if and only if they
belong to the same scalar orbit.

For a self-extension, the scalar orbits on
$\mathbb C^4\setminus\{0\}$ are parametrized by $\mathbb P^3$.
For the distinct pair in item~3, the extension space is one-dimensional,
so there is one nonzero scalar orbit. The criterion in
Theorem~\ref{thm:complete-Ext1-classification} is symmetric under
interchanging the two parameter pairs; hence the reverse extension
space is also one-dimensional. The two resulting middle terms are
not isomorphic, since their unique simple socles are nonisomorphic.
This proves the theorem.
\end{proof}

\subsection{Uniserial indecomposable modules of arbitrary Loewy length}

The preceding theorem classifies all indecomposable objects of length
two. The category also contains uniserial indecomposable objects of
arbitrarily large finite length.

\begin{proposition}\label{prop:uniserial-modules-arbitrary-length}
For every $\lambda,\bar\lambda\in\mathbb C$ and every integer
$n\geq1$, there exists a uniserial indecomposable module
$E_n(\lambda,\bar\lambda)\in\mathcal R$ of composition length and
Loewy length $n$, all of whose composition factors are isomorphic to
$\Delta_F(\lambda,\bar\lambda)$. More precisely,
\[
\operatorname{rad}^k E_n(\lambda,\bar\lambda)
= M(\lambda,\bar\lambda)\otimes
\varepsilon^k\mathbb C[\varepsilon]/(\varepsilon^n),
\qquad 0\leq k\leq n.
\]
\end{proposition}

\begin{proof}
Let
\[
V_n=\mathbb C[\varepsilon]/(\varepsilon^n),
\]
and let $J:V_n\to V_n$ be multiplication by $\varepsilon$. Put
\[
\chi_0=\frac{\bar\lambda^2}{2},
\qquad
\chi_1=(\lambda+2)\bar\lambda,
\]
and set, as a vector space,
\[
E_n(\lambda,\bar\lambda)
=M(\lambda,\bar\lambda)\otimes_{\mathbb C}V_n.
\]
Using the algebra isomorphism in
Proposition~\ref{prop:localized-algebra-as-differential-operators},
we make this a $U_F$-module as follows: $\mathcal D(A)$ acts on the
first tensor factor, while the central generators act by
\[
\begin{aligned}
z_0\cdot(m\otimes v)
 &=\chi_0m\otimes v+m\otimes Jv,\\
z_1\cdot(m\otimes v)
 &=\chi_1m\otimes v.
\end{aligned}
\]
The filtration
\[
E_n\supset M\otimes\varepsilon V_n\supset\cdots\supset
M\otimes\varepsilon^{n-1}V_n\supset0
\]
is a filtration by $U_F$-submodules, and every successive quotient
is isomorphic to $\Delta_F(\lambda,\bar\lambda)$. Hence
$E_n\in\mathcal R$ and its composition length is $n$.

We prove that this filtration is the unique composition series.
First, $M=M(\lambda,\bar\lambda)$ is simple as a
$\mathcal D(A)$-module: any $\mathcal D(A)$-submodule is stable under
$\mathcal D(A)$ and under the scalar actions of $z_0,z_1$, hence is a
$U_F$-submodule of the corresponding localized Verma module.
Moreover,
\[
\operatorname{End}_{\mathcal D(A)}(M)=\mathbb C.
\]
Indeed, an endomorphism is multiplication by an element $r\in A$;
commuting with $D$ and $Y$ forces $D(r)=Y(r)=0$, so $r$ is constant.

As a $\mathcal D(A)$-module, $E_n$ is therefore a direct sum of $n$
copies of the simple module $M$. Since its endomorphism ring is
$\mathbb C$, every $\mathcal D(A)$-submodule of $E_n$ has the form
$M\otimes W$ for a unique vector subspace $W\subseteq V_n$.
Such a submodule is a $U_F$-submodule precisely when it is stable
under $z_0$, or equivalently when $J(W)\subseteq W$; the action of
$z_1$ imposes no additional condition. The $J$-invariant subspaces
of the cyclic module $V_n=\mathbb C[\varepsilon]/(\varepsilon^n)$
are exactly its ideals
\[
V_n,\ \varepsilon V_n,\ \ldots,
\varepsilon^{n-1}V_n,\ 0.
\]
Thus the displayed filtration is the complete submodule lattice of
$E_n$. In particular, $E_n$ is uniserial, and its radical filtration
is exactly the displayed filtration. Its Loewy length is $n$.
\end{proof}

The preceding proposition gives a particularly simple uniserial family,
obtained by letting only one central element act nonsemisimply.  In a
one-simple block there is, in fact, a complete description of all
uniserial objects.  We record it here, using the equivalence with
finite-dimensional modules over $P_4$ established in
Theorem~\ref{thm:one-simple-block-equivalence} below.

\begin{proposition}\label{prop:uniserial-one-simple-classification}
Let $S$ be a simple object and let $M\in\mathcal R(S)$ have composition
length $n$.  Then $M$ is uniserial if and only if, under the equivalence
of Theorem~\ref{thm:one-simple-block-equivalence}, it is isomorphic to
$P_4/I$, where $I$ is an ideal such that $P_4/I$ is a local uniserial
algebra of dimension $n$.  Equivalently, after identifying
$P_4/I$ with $\mathbb C[\varepsilon]/(\varepsilon^n)$, the quotient map
can be written
\[
 u_i\longmapsto p_i(\varepsilon),\qquad
 p_i(\varepsilon)\in\varepsilon\mathbb C[\varepsilon]/(\varepsilon^n),
 \quad 1\leq i\leq4,
\]
where at least one $p_i$ has a nonzero coefficient of $\varepsilon$.
Two such quadruples $(p_1,\ldots,p_4)$ and
$(p'_1,\ldots,p'_4)$ define isomorphic modules if and only if they
are related by an automorphism of
$\mathbb C[\varepsilon]/(\varepsilon^n)$, that is, by simultaneous
substitution
\[
 \varepsilon\longmapsto
 a_1\varepsilon+a_2\varepsilon^2+\cdots+a_{n-1}\varepsilon^{n-1},
 \qquad a_1\ne0.
\]
For every such module,
\[
 \operatorname{rad}^kM=\mathfrak m^kM,
 \qquad
 \operatorname{soc}^kM=\{v\in M:\mathfrak m^kv=0\},
 \qquad 0\leq k\leq n.
\]
In particular, its Loewy length is $n$ and every radical and socle
layer is isomorphic to $S$.
\end{proposition}

\begin{proof}
By Theorem~\ref{thm:one-simple-block-equivalence}, it is enough to
work with finite-dimensional $P_4$-modules supported at the maximal
ideal $\mathfrak m=(u_1,u_2,u_3,u_4)$.  Such a module is uniserial if
and only if its submodule lattice is a chain.  Its top is therefore
one-dimensional.  If $v$ lifts a generator of the top, Nakayama's
lemma (or its elementary nilpotent form) shows that $v$ generates the
whole module.  Thus the module is cyclic and has the form $P_4/I$.
Since its submodules are precisely the ideals of this quotient, the
quotient is a finite-dimensional commutative local uniserial algebra.
Its maximal ideal is principal, say $(\varepsilon)$, and its residue
field is $\mathbb C$; hence it is isomorphic to
$\mathbb C[\varepsilon]/(\varepsilon^n)$.

A homomorphism $P_4\to\mathbb C[\varepsilon]/(\varepsilon^n)$ defining
such a quotient sends each $u_i$ into the maximal ideal.  It is
surjective precisely when the images generate that maximal ideal,
which is equivalent to at least one image having a nonzero linear
coefficient.  Two surjections have the same kernel precisely when
they differ by an automorphism of the target algebra.  Every
automorphism of $\mathbb C[\varepsilon]/(\varepsilon^n)$ has the
substitution form displayed in the statement.

Finally, for a finite-length module over a commutative local algebra,
the radical is the product by its maximal ideal.  Iterating gives
$\operatorname{rad}^kM=\mathfrak m^kM$.  The socle filtration is the
annihilator filtration displayed above.  Since the module is
uniserial of length $n$, both filtrations have $n$ nonzero successive
factors, all isomorphic to the unique simple object $S$.
\end{proof}

\subsection{Further indecomposables and higher extensions}

The preceding results do not give a classification of all
indecomposable objects of $\mathcal R$. The $\operatorname{Ext}^1$
classification determines all indecomposable objects of composition
length two, while Proposition~\ref{prop:uniserial-modules-arbitrary-length}
exhibits only a particular family of indecomposable modules of larger
length. In general, an object with a composition series of length at
least three is built through successive extensions, and its isomorphism
class is not determined solely by the individual $\operatorname{Ext}^1$
classes between its composition factors. One must also understand the
compatibility of successive extensions, the action of automorphisms of
the intermediate modules, and the relations represented by Yoneda
products in higher extension groups.

The decomposition
\[
U_F\cong\mathcal D(A)\otimes_{\mathbb C}\mathbb C[z_0,z_1]
\]
also indicates a source of additional complexity. Fix
$S=M(\lambda,\bar\lambda)\otimes\mathbb C_{\chi}$, where
$\chi=(\chi_0,\chi_1)$ is its central character. For any
finite-dimensional vector space $V$ and any pair of commuting
nilpotent endomorphisms $N_0,N_1$ of $V$, one obtains a $U_F$-module
$M(\lambda,\bar\lambda)\otimes V$ by letting
\[
z_i=\chi_i I+N_i,\qquad i=0,1.
\]
This module belongs to $\mathcal R$: commuting nilpotent endomorphisms
have a common nonzero vector in their joint kernel, and induction on
$\dim V$ gives a composition series all of whose factors are $S$.
Since $\operatorname{End}_{\mathcal D(A)}(M(\lambda,\bar\lambda))=\mathbb C$,
isomorphism in this subfamily is precisely simultaneous similarity
of the pairs $(N_0,N_1)$. The uniserial modules constructed above
correspond to the special case $(N_0,N_1)=(J,0)$, with $J$ a single
nilpotent Jordan block. Thus, even this restricted family leads to a
nontrivial matrix-classification problem. A systematic study of these
modules, of higher extension groups, and ultimately of the
indecomposable objects of $\mathcal R$ will be taken up elsewhere.

\subsection{A four-parameter family and its Loewy structure}
\label{subsec:four-parameter-family}

The construction using nilpotent actions of the two central elements
can be enlarged to include the two independent self-extension
parameters coming from the differential-operator part.  In fact, all
four directions in
\(\operatorname{Ext}^1_{\mathcal R}(S,S)\) can be incorporated at
once.

Fix \(S=\Delta_F(\lambda,b)\), with central character
\(\chi=(\chi_0,\chi_1)\), where \(\chi_0=b^2/2\) and
\(\chi_1=(\lambda+2)b\).  Set
\(P_4=\mathbb C[u_1,u_2,u_3,u_4]\) and
\(\mathfrak n=(u_1,u_2,u_3,u_4)\).
Let \(\mathsf{mod}^{\mathrm{fd}}_{\mathfrak n}(P_4)\) be the category
of finite-dimensional \(P_4\)-modules on which \(\mathfrak n\) acts
nilpotently.  Equivalently, an object is a finite-dimensional vector
space \(V\) equipped with four pairwise commuting nilpotent
endomorphisms \(N_1,N_2,N_3,N_4\), the actions of
\(u_1,u_2,u_3,u_4\), respectively.

We use the coordinates \(t=xy^{-1}\) and \(y\), so that
\(A=\mathbb C[t^{\pm1},y^{\pm1}]\),
\(D=y\partial_y\), and \(Y=\partial_t\).
For such a module \(V\), define
\[
 \Phi(V)=A\otimes_{\mathbb C}V.
\]
Using the algebra decomposition
\(U_F\cong\mathcal D(A)\otimes\mathbb C[z_0,z_1]\),
we give \(\Phi(V)\) the following action:
\begin{align*}
 x(a\otimes v)&=xa\otimes v,
 &y(a\otimes v)&=ya\otimes v,\\
 h&=\lambda-2D+2N_1,
 &\bar h&=b-2Y+2t^{-1}N_2,\\
 z_0&=\chi_0 I+N_3,
 &z_1&=\chi_1 I+N_4.
\end{align*}
Here the endomorphisms \(N_i\) act on the second tensor factor.
These formulas define a \(U_F\)-module: the relations in the
\(\mathcal D(A)\)-factor follow from
\([D,Y]=0\), \(D(t^{-1})=0\), and the fact that the \(N_i\)
commute, while \(z_0,z_1\) act centrally.

\begin{proposition}\label{prop:four-parameter-family}
The assignment \(V\mapsto\Phi(V)\) defines a fully faithful exact
functor
\[
 \Phi:\mathsf{mod}^{\mathrm{fd}}_{\mathfrak n}(P_4)
 \longrightarrow\mathcal R.
\]
In particular, it preserves indecomposability.  Moreover, if
\(\mathfrak n^kV\) denotes the subspace generated by all products
of \(k\) of the operators \(N_1,N_2,N_3,N_4\), then
\[
 \operatorname{rad}^{k}\Phi(V)=A\otimes\mathfrak n^kV,
 \qquad k\geq0,
\]
and
\[
 \operatorname{soc}^{k}\Phi(V)
 =A\otimes\{v\in V:\mathfrak n^k v=0\},
 \qquad k\geq1.
\]
Consequently, the Loewy length of \(\Phi(V)\) is the least integer
\(k\) such that \(\mathfrak n^kV=0\).
\end{proposition}

\begin{proof}
First, we show that \(\Phi(V)\) belongs to \(\mathcal R\).  Since
the four endomorphisms commute and are nilpotent, they have a common
nonzero vector in their joint kernel.  Indeed, successively taking
kernels preserves a nonzero subspace because each kernel is stable
under the remaining commuting nilpotent endomorphisms.  Applying the
same argument to the quotient, we obtain a complete flag
\[
 0=V_0\subset V_1\subset\cdots\subset V_d=V,
 \qquad \dim(V_j/V_{j-1})=1,
\]
stable under all four \(N_i\), with each \(N_i\) acting trivially on
every quotient.  The induced filtration of \(A\otimes V\) is a
filtration by \(U_F\)-submodules with all successive quotients
isomorphic to \(S\).  Thus \(\Phi(V)\in\mathcal R\).

Exactness is immediate from the exactness of
\(A\otimes_{\mathbb C}-\).

To prove full faithfulness, let
\(F:\Phi(V)\to\Phi(W)\) be a \(U_F\)-homomorphism.  Since it
commutes with multiplication by \(x\) and \(y\), it is
\(A\)-linear and is therefore represented by a matrix
\(F\in A\otimes\operatorname{Hom}_{\mathbb C}(V,W)\).  The
intertwining relations for \(h\) and \(\bar h\) are
\[
 D(F)=N_1^W F-FN_1^V,
 \qquad
 Y(F)=t^{-1}(N_2^W F-FN_2^V).
\]
The endomorphism
\(F\mapsto N_i^W F-FN_i^V\) of
\(\operatorname{Hom}_{\mathbb C}(V,W)\) is nilpotent for each
\(i\), since its two commuting summands are nilpotent.
Now
\[
 A=\bigoplus_{r\in\mathbb Z}y^r\mathbb C[t,t^{-1}],
 \qquad D|_{y^r\mathbb C[t,t^{-1}]}=r.
\]
The first intertwining equation and nilpotence imply that all
components of nonzero \(D\)-degree vanish.  Hence
\(F\in\mathbb C[t,t^{-1}]\otimes\operatorname{Hom}(V,W)\),
and the same equation gives
\(N_1^W F=FN_1^V\).  Write
\[
 F=\sum_{m\in\mathbb Z}t^mF_m.
\]
The second equation becomes
\[
 (mI-\Delta_2)F_m=0,
 \qquad
 \Delta_2(F_m)=N_2^W F_m-F_mN_2^V.
\]
For \(m\ne0\), the operator \(mI-\Delta_2\) is invertible, because
\(\Delta_2\) is nilpotent.  Thus \(F_m=0\) for \(m\ne0\),
and the term \(m=0\) gives
\(N_2^W F_0=F_0N_2^V\).  Therefore \(F\) is constant and
intertwines \(N_1,N_2\).  Finally, commutation with \(z_0,z_1\)
is equivalent to intertwining \(N_3,N_4\).  Conversely, every
linear map intertwining all four operators defines a
\(U_F\)-homomorphism.  This proves full faithfulness.

It remains to identify the socle and radical filtrations.  Let
\(\mathbb C_0=P_4/\mathfrak n\), so that
\(\Phi(\mathbb C_0)=S\).  By full faithfulness, the simple
submodules of \(\Phi(V)\) correspond exactly to the
\(P_4\)-maps \(\mathbb C_0\to V\).  Their images span
\(A\otimes\operatorname{soc}_{P_4}V\), where
\[
 \operatorname{soc}_{P_4}V
 =\{v\in V:\mathfrak n v=0\}.
\]
Thus \(\operatorname{soc}\Phi(V)=A\otimes\operatorname{soc}_{P_4}V\).
Similarly, every maximal submodule of \(\Phi(V)\) is the kernel
of a surjection onto its only possible simple quotient \(S\).
Full faithfulness identifies these surjections with the nonzero
\(P_4\)-maps \(V\to\mathbb C_0\), so
\[
 \operatorname{rad}\Phi(V)=A\otimes\operatorname{rad}_{P_4}V
 =A\otimes\mathfrak n V.
\]
Applying the same argument to successive submodules and quotients
gives the displayed formulas for all radical and socle layers.
Finally, full faithfulness identifies the endomorphism algebras of
\(V\) and \(\Phi(V)\), so idempotents, and hence decompositions,
are preserved.  The assertion about Loewy length follows from the
radical formula.
\end{proof}

This construction contains the four independent self-extension
directions found in Theorem~\ref{thm:complete-Ext1-classification}.
Indeed, for \(V=\mathbb C[\epsilon]/(\epsilon^2)\), letting
\(u_i\) act by \(a_i\epsilon\) gives the general linear combination
of the four basis classes: the two differential-operator classes
are represented by the off-diagonal parts of \(h\) and \(\bar h\),
and the other two by those of \(z_0,z_1\).  Thus the family is not
merely an additional example; it realizes all self-extensions of a
fixed simple object at first order.

It follows that classifying the indecomposable objects in this
particular full subcategory already requires classifying finite-
dimensional vector spaces equipped with four commuting nilpotent
endomorphisms, up to simultaneous similarity.  This is a substantial
matrix problem in its own right.  The proposition therefore provides
a concrete and large family of indecomposables, together with their
socle and radical filtrations, without suggesting that it exhausts
all indecomposables of \(\mathcal R\).

\subsection{Higher extensions in the ambient module category}
\label{subsec:ambient-higher-ext}

There is also a useful higher-extension calculation in the ambient
category of all \(U_F\)-modules.  It should be distinguished from
the corresponding problem internal to \(\mathcal R\), since the
latter is a full Serre subcategory but its inclusion does not by
itself identify higher Yoneda extension groups.

Let \(S=\Delta_F(\lambda,b)\), let
\(M=M(\lambda,b)\) be its rank-one \(\mathcal D(A)\)-module, and
let \(\chi=(b^2/2,(\lambda+2)b)\) be its central character.  The
module \(M\) is a rank-one integrable connection over \(A\): the
operators corresponding to \(D,Y\) act by
\[
 \nabla_D=D-\frac{\lambda}{2},
 \qquad
 \nabla_Y=Y-\frac{b}{2}.
\]
The Spencer resolution for a locally free module with integrable
connection has terms
\[
 P_p=\mathcal D(A)\otimes_A
 \bigl(\textstyle\bigwedge^p_A\operatorname{Der}_{\mathbb C}(A)
 \otimes_A M\bigr),
 \qquad 0\leq p\leq2,
\]
and augmentation \(P_0\to M\), \(P\otimes m\mapsto Pm\).
For the commuting frame \(D,Y\), its degree-one differential is
\begin{align*}
 d_1(P\otimes D\otimes m)&=PD\otimes m-P\otimes\nabla_Dm,\\
 d_1(P\otimes Y\otimes m)&=PY\otimes m-P\otimes\nabla_Ym,
\end{align*}
and its degree-two differential is
\begin{align*}
 d_2(P\otimes(D\wedge Y)\otimes m)
 &=PD\otimes Y\otimes m-PY\otimes D\otimes m\\
 &\quad-P\otimes Y\otimes\nabla_Dm
       +P\otimes D\otimes\nabla_Ym.
\end{align*}
The complex is exact by the PBW filtration: its associated graded is
the Koszul complex for the commuting symbols of \(D,Y\).  Since
\(\operatorname{Der}_{\mathbb C}(A)\) and \(M\) are free over
\(A\), its terms are free left \(\mathcal D(A)\)-modules.  After
applying \(\operatorname{Hom}_{\mathcal D(A)}(-,M)\), the resulting
complex is the algebraic de Rham complex of
\(\operatorname{End}_A(M)\) with its induced connection.  This
endomorphism connection is trivial, and hence
\[
 \operatorname{Ext}^p_{\mathcal D(A)}(M,M)
 \cong H^p_{\mathrm{dR}}(A).
\]
For the Laurent polynomial algebra in two variables,
\[
 H^\bullet_{\mathrm{dR}}(A)
 \cong\bigwedge^\bullet_{\mathbb C}
 \operatorname{span}_{\mathbb C}
 \left\{\left[\frac{dx}{x}\right],
       \left[\frac{dy}{y}\right]\right\}.
\]
On the other hand, the Koszul resolution for the residue module
\(\mathbb C_\chi\) over \(\mathbb C[z_0,z_1]\) gives
\[
 \operatorname{Ext}^\bullet_{\mathbb C[z_0,z_1]}
 (\mathbb C_\chi,\mathbb C_\chi)
 \cong\bigwedge^\bullet\mathbb C^2.
\]
The tensor-product decomposition of \(U_F\) and the Kunneth
formula therefore yield the following ambient Yoneda algebra:
\[
 \operatorname{Ext}^\bullet_{U_F}(S,S)
 \cong H^\bullet_{\mathrm{dR}}(A)\otimes
       \bigwedge^\bullet\mathbb C^2
 \cong\bigwedge^\bullet\mathbb C^4.
\]
In particular,
\[
 \dim\operatorname{Ext}^n_{U_F}(S,S)
 =\begin{cases}
 1,&n=0,\\
 4,&n=1,\\
 6,&n=2,\\
 4,&n=3,\\
 1,&n=4,\\
 0,&n>4.
 \end{cases}
\]
The degree-one result agrees with
Theorem~\ref{thm:complete-Ext1-classification}.  For \(n\geq2\),
however, the displayed groups are explicitly the extension groups
in \(U_F\text{-}\mathrm{Mod}\).  It remains to determine whether
the natural comparison maps
\[
 \operatorname{Ext}^n_{\mathcal R}(S,S)
 \longrightarrow
 \operatorname{Ext}^n_{U_F}(S,S)
\]
are isomorphisms, and, if not, to determine the kernel and cokernel of these
comparison maps.  This is a separate higher-extension problem for the
finite-length category \(\mathcal R\).

\subsection{Contragredient duality on the localized category}

We now use the differential-operator description to define a
contravariant duality on $\mathcal R$. Recall that
\[
 A=\mathbb C[x^{\pm1},y^{\pm1}],\qquad
 D=x\frac{\partial}{\partial x}+y\frac{\partial}{\partial y},
 \qquad Y=y\frac{\partial}{\partial x},
\]
so that $D,Y$ form an $A$-basis of $\operatorname{Der}_{\mathbb C}(A)$.
Thus an arbitrary $\delta\in\operatorname{Der}_{\mathbb C}(A)$ is
uniquely of the form $\delta=aD+bY$ with $a,b\in A$. It is a
(regular algebraic) vector field on $\operatorname{Spec}A$, and in
the $U_F$-module structure it acts through the differential-operator
factor $\mathcal D(A)$.

We use the rank-one $A$-module of algebraic top differential forms
\[
 \Omega_A=\bigwedge_A^2\Omega_A^1=A\,\omega,
 \qquad \omega=dx\wedge dy.
\]
For clarity, the Lie derivative of forms is defined by Cartan's
formula
\[
 \mathcal L_\delta=d\,\iota_\delta+\iota_\delta d,
\]
where $d$ is the algebraic de Rham differential and $\iota_\delta$
is contraction with the vector field $\delta$. In particular,
$\mathcal L_\delta(a)=\delta(a)$ for $a\in A$. If
$\delta=P\partial_x+Q\partial_y$ and $g\in A$, this gives
\begin{equation}\label{eq:lie-derivative-top-form}
 \mathcal L_\delta(g\omega)
 =\bigl(\delta(g)+g(\partial_xP+\partial_yQ)\bigr)\omega.
\end{equation}
For the two derivations used above, we therefore have
\[
 \mathcal L_D(g\omega)=(D(g)+2g)\omega,
 \qquad
 \mathcal L_Y(g\omega)=Y(g)\omega,
\]
and, in particular,
\[
 \mathcal L_D(\omega)=2\omega,
 \qquad \mathcal L_Y(\omega)=0.
\]

The usual full algebraic dual $\operatorname{Hom}_{\mathbb C}(M,\mathbb C)$
is not the appropriate dual for this category. Even after choosing an
anti-involution to turn it into a left module, it is generally much
larger than a finite-length $U_F$-module and does not preserve the
finite-rank $A$-module structure that characterizes objects of
$\mathcal R$. Already for the underlying $A$-module $M=A$, the full
dual consists of all linear functionals on the Laurent-monomial basis
and is not a finite-rank $A$-module. The usual restricted dual used
in weight categories does not remedy this: its standard finite-weight-
space construction is unavailable because the $h$-weight spaces
here are infinite-dimensional. Taking the full algebraic dual of each
such weight space would reproduce the same size problem. Indeed, in
a localized Verma module,
\[
 (\Delta_F(\lambda,\bar\lambda))_{\lambda-2N}
 =\bigoplus_{i\in\mathbb Z}
   \mathbb C\,x^i y^{N-i}v_{\lambda,\bar\lambda},
 \qquad N\in\mathbb Z.
\]
There is therefore no finite-dimensional weight-space dual of the
usual kind that stays within $\mathcal R$. Instead, the relevant
finiteness property is finite freeness over $A$; the proposition below
recalls that every object of $\mathcal R$ has precisely this property.

\begin{proposition}\label{prop:R-objects-finite-free-A}
Every object of $\mathcal R$ is a finite free $A$-module. More
precisely, its $A$-rank is equal to its composition length.
\end{proposition}

\begin{proof}
Every simple object of $\mathcal R$ is a localized Verma module
$\Delta_F(\lambda,\bar\lambda)\cong M(\lambda,\bar\lambda)$,
whose underlying $A$-module is free of rank one. Let $M\in\mathcal R$
and choose a composition series. Inductively, suppose that the
penultimate term $M'$ is finite free over $A$ and that the simple
quotient $S$ is free of rank one over $A$. The short exact sequence
of $A$-modules
\[
0\longrightarrow M'\longrightarrow M\longrightarrow S
\longrightarrow0
\]
splits because $S$ is projective as an $A$-module. Thus $M$ is
finite free over $A$, and its rank is the sum of the ranks of $M'$
and $S$. Induction proves the assertion.
\end{proof}

\begin{definition}\label{def:contragredient-dual-R}
For $M\in\mathcal R$, define
\[
M^\vee=\operatorname{Hom}_A(M,\Omega_A),
\]
the $A$-module of $A$-linear maps from $M$ to the module of top
forms. The $A$-action is pointwise multiplication. For an arbitrary
$\delta\in\operatorname{Der}_{\mathbb C}(A)$ (equivalently,
$\delta=aD+bY$ with $a,b\in A$), let $\delta\cdot m$ denote its
action on $M$ through the $\mathcal D(A)$-factor, and define
\begin{equation}\label{eq:dual-connection-formula}
(\delta\cdot\varphi)(m)
=\mathcal L_\delta(\varphi(m))-\varphi(\delta\cdot m),
\qquad m\in M.
\end{equation}
Here $\mathcal L_\delta$ is the Lie derivative on $\Omega_A$ defined
by Cartan's formula above. The central elements act by transposition:
\[
(z_i\cdot\varphi)(m)=\varphi(z_i\cdot m),
\qquad i=0,1.
\]
The use of $\Omega_A$, rather than the trivial coefficient module
$A$, incorporates the divergence term of the formal adjoint. This
point is essential, not just a choice of notation. If one used $A$
instead, the dual of $\Delta_F(\lambda,\bar\lambda)$ would have
$h$-parameter $-\lambda$ and $\bar h$-parameter $-\bar\lambda$,
whereas transposition leaves its $Z_1$-eigenvalue equal to
$(\lambda+2)\bar\lambda$. The localized Verma module with parameters
$(-\lambda,-\bar\lambda)$ has $Z_1$-eigenvalue
$(\lambda-2)\bar\lambda$, which is different when
$\bar\lambda\ne0$. With $\Omega_A$, the identity
$\mathcal L_D(\omega)=2\omega$ supplies the additional shift by
$2$ in the $D$-action; the dual parameters become
$(-\lambda-4,-\bar\lambda)$, whose two central eigenvalues agree
with those of the original module. Thus the canonical module of top
forms is precisely the coefficient module that makes this duality
compatible with the central character. Since objects of $\mathcal R$
are finite free over $A$, this $A$-dual remains finite free and, as
shown below, is exact on $\mathcal R$. These formulas define a
contravariant $U_F$-module construction.
\end{definition}

\begin{theorem}\label{thm:contragredient-duality-R}
The construction in Definition~\ref{def:contragredient-dual-R}
defines an exact contravariant equivalence
\[
(\cdot)^\vee:\mathcal R\longrightarrow\mathcal R
\]
whose square is naturally isomorphic to the identity. On simple
objects it is given by
\begin{equation}\label{eq:dual-localized-Verma}
\Delta_F(\lambda,\bar\lambda)^\vee
\cong
\Delta_F(-\lambda-4,-\bar\lambda).
\end{equation}
In particular, the duality preserves the central elements $Z_0,Z_1$
and every quadratic Casimir $C_B$ associated with a nondegenerate
invariant symmetric form $B$.
\end{theorem}

\begin{proof}
The formula \eqref{eq:dual-connection-formula} is $A$-linear in
$m$: this follows from the Leibniz rule for Lie differentiation and
$\delta(am)=\delta(a)m+a\delta(m)$. The same formula gives the
usual dual connection, so the defining relations of $\mathcal D(A)$
are satisfied. The transposed actions of $z_0,z_1$ commute with
$\mathcal D(A)$ and with one another. Hence $M^\vee$ is a
$U_F$-module.

We first calculate the dual of a simple object. Identify
$M(\lambda,\bar\lambda)$ with $A$. The operator corresponding to
$D$ acts as $D_A-\lambda/2$, and the operator corresponding to
$Y$ acts as $Y_A-\bar\lambda/2$, where $D_A,Y_A$ denote the
derivations of $A$ defined above. An $A$-linear map
$A\to\Omega_A$ is determined by its value $g\omega$ at $1$.
Formula~\eqref{eq:dual-connection-formula} and
$\mathcal L_D\omega=2\omega$, $\mathcal L_Y\omega=0$ show that
on the dual rank-one $A$-module the corresponding operators act by
\[
D_A+2+\frac{\lambda}{2},
\qquad
Y_A+\frac{\bar\lambda}{2}.
\]
Consequently, $h=-2D$ and $\bar h=-2Y$ act as
\[
-\lambda-4-2D,
\qquad
-\bar\lambda-2Y,
\]
respectively. This is the differential-operator part of
$M(-\lambda-4,-\bar\lambda)$. Since $z_0,z_1$ act by transposition
and are scalar on the original simple, they act on the dual by the
same scalars. These are exactly the central characters of
$\Delta_F(-\lambda-4,-\bar\lambda)$, because
\[
\chi(-\lambda-4,-\bar\lambda)
=\left(\frac{\bar\lambda^2}{2},
              (\lambda+2)\bar\lambda\right)
=\chi(\lambda,\bar\lambda).
\]
This proves \eqref{eq:dual-localized-Verma}.

By Proposition~\ref{prop:R-objects-finite-free-A}, every object
of $\mathcal R$ is finite free over $A$. In every short exact
sequence in $\mathcal R$, the quotient is therefore projective as
an $A$-module, so the sequence splits over $A$. It follows that
$\operatorname{Hom}_A(-,\Omega_A)$ is exact on $\mathcal R$.
If
\[
0=M_0\subset M_1\subset\cdots\subset M_r=M
\]
is a composition series, each sequence
\[
0\longrightarrow M_{i-1}\longrightarrow M_i
\longrightarrow M_i/M_{i-1}\longrightarrow0
\]
dualizes to a short exact sequence in the reverse direction.
By \eqref{eq:dual-localized-Verma}, the dual of every simple
quotient $M_i/M_{i-1}$ is a localized Verma module. Induction on
$i$, using closure under extensions, now gives $M_i^\vee\in\mathcal R$
for all $i$, and in particular $M^\vee\in\mathcal R$.

Finally, since $M$ is finite projective over $A$, the evaluation
map
\[
M\longrightarrow
\operatorname{Hom}_A(\operatorname{Hom}_A(M,\Omega_A),\Omega_A),
\qquad
m\longmapsto(\varphi\mapsto\varphi(m)),
\]
is an isomorphism. The dual-connection formula shows that it is
$U_F$-linear, including for the transposed central actions. Hence
$M\cong M^{\vee\vee}$ naturally. This proves that the functor is
an exact contravariant equivalence of $\mathcal R$.

The anti-involution underlying this duality is the formal adjoint
for $\omega=dx\wedge dy$ from
Corollary~\ref{cor:formal-adjoint-anti-involution}; it fixes
$Z_0,Z_1$. The last assertion follows from
\eqref{eq:Casimir-from-invariant-form-Takiff}.
\end{proof}

\begin{definition}\label{def:n-simple-block}
A \emph{block} of a finite-length abelian category is a nonzero
indecomposable direct factor in its decomposition as a direct sum
of full Serre subcategories.  A block is called an
\emph{$n$-simple block} if it contains exactly $n$ isomorphism
classes of simple objects.  Thus a one-simple block has one simple
object up to isomorphism, a two-simple block has two, and so on.
\end{definition}

\subsection{Blocks and projective objects of the category $\mathcal R$}

The classification of first extensions also determines the blocks of
$\mathcal R$.  To state this precisely, write
\[
 \chi(\lambda,b)=\left(\frac{b^2}{2},(\lambda+2)b\right),
 \qquad \Gamma(\lambda)=\lambda+2\mathbb Z.
\]
Here $\chi(\lambda,b)$ is the joint central character of
$Z_0,Z_1$, while $\Gamma(\lambda)$ is the coset containing the
$h$-weights of $\Delta_F(\lambda,b)$.

\begin{proposition}\label{prop:block-decomposition-R}
Put
\[
 \mathfrak B=\{(\chi(\lambda,b),\Gamma(\lambda)):\lambda,b\in\mathbb C\}.
\]
For $(\chi,\Gamma)\in\mathfrak B$, let $\mathcal R_{\chi,\Gamma}$
be the full subcategory of objects all of whose composition factors
have central character $\chi$ and $h$-weight coset $\Gamma$.
Every object $M\in\mathcal R$ has a canonical finite direct-sum
decomposition
\[
 M=\bigoplus_{(\chi,\Gamma)\in\mathfrak B}M_{\chi,\Gamma},
\]
where $M_{\chi,\Gamma}$ is the sum of all joint generalized
$Z_0,Z_1$-eigenspaces of character $\chi$ and generalized
$h$-eigenspaces whose eigenvalues belong to $\Gamma$.
Each nonzero summand is an object of $\mathcal R$, and the resulting
full subcategories $\mathcal R_{\chi,\Gamma}$ give the block
decomposition of $\mathcal R$.

Every block has either one or two simple objects.  More precisely:
\begin{enumerate}
\item If $b=0$, the block containing
      $\Delta_F(\lambda,0)$ has the single simple object
      $\Delta_F(\lambda,0)$, where $\lambda$ is understood modulo
      $2\mathbb Z$.
\item If $b\ne0$ and $\lambda+2\notin\mathbb Z$, the block
      containing $\Delta_F(\lambda,b)$ has this single simple object.
\item If $b\ne0$ and $\lambda+2\in\mathbb Z$, the block has
      precisely the two nonisomorphic simple objects
      \[
       \Delta_F(\lambda,b),
       \qquad \Delta_F(-\lambda-4,-b).
      \]
\end{enumerate}
In the two-simple case, the extension groups between the two
nonisomorphic simples are one-dimensional in both directions.
\end{proposition}

\begin{proof}
Every simple object $S=\Delta_F(\lambda,b)$ has scalar actions
of $Z_0,Z_1$ and a diagonalizable action of $h$, with spectrum
contained in $\lambda+2\mathbb Z$.  Local finiteness of the action
of $h$ is preserved under extensions, and hence holds on every
finite-length object of $\mathcal R$.

The central algebra $\mathbb C[Z_0,Z_1]$ also acts locally finitely
on every object of $\mathcal R$.  Indeed, on the finitely many
composition factors of a given object, each $Z_i$ has only finitely
many eigenvalues; a product of sufficiently high powers of the
corresponding linear factors annihilates the whole object.  Thus
the usual joint primary decomposition for the commuting operators
$Z_0,Z_1$ gives a finite direct sum of central-character subspaces.

On each such subspace, local finiteness of $h$ gives the direct sum
of its generalized eigenspaces.  Group these generalized
eigenspaces according to their cosets in $\mathbb C/2\mathbb Z$.
The resulting subspaces are $U_F$-submodules: the generators
$e,\bar e$ raise generalized $h$-eigenvalues by $2$, the
generators $f,\bar f$ lower them by $2$, the generators $h,\bar h$
preserve them, and $Z_0,Z_1$ are central.  The same is true of
$f^{-1},\bar f^{-1}$ in $U_F$.  This proves the asserted canonical
decomposition.

It remains to identify the simple objects in each summand.  Two
localized Verma modules $\Delta_F(\lambda,b)$ and
$\Delta_F(\lambda',b')$ belong to the same summand precisely when
\[
 \chi(\lambda,b)=\chi(\lambda',b'),
 \qquad \lambda-\lambda'\in2\mathbb Z.
\]
The equality of the first central coordinates gives $b'=b$ or
$b'=-b$.  If $b'=b\ne0$, equality of the second coordinates gives
$\lambda'=\lambda$.  If $b'=b=0$, the equality of the $h$-cosets
says exactly that the two localized Verma modules are isomorphic.
If $b'=-b\ne0$, equality of the second central coordinates gives
$\lambda'=-\lambda-4$, and equality of the $h$-cosets is then
equivalent to $\lambda+2\in\mathbb Z$.  This proves the list.

Finally, in the two-simple case the second line of
Theorem~\ref{thm:complete-Ext1-classification} gives a
one-dimensional extension group in one direction.  Its condition
is symmetric in the two parameter pairs, so the reverse extension
group is also one-dimensional.  In a one-simple block the
self-extension group is $\mathbb C^4$.  Thus the simple objects in
each listed summand are connected by nonzero first extensions,
which proves that these summands are exactly the blocks.
\end{proof}

For later use, the first and last Loewy layers of an object can be
read directly from homomorphisms to and from the simple objects of
its block.  If $M$ belongs to a block whose simple objects are
$S_1,\ldots,S_r$ (where $r\leq2$), then, since
$\operatorname{End}_{U_F}(S_i)=\mathbb C$ and
$\operatorname{Hom}_{U_F}(S_i,S_j)=0$ for $i\ne j$,
\[
 \operatorname{soc}M\cong
 \bigoplus_{i=1}^r S_i^{\,\oplus\dim\operatorname{Hom}_{U_F}(S_i,M)},
 \qquad
 \operatorname{top}M\cong
 \bigoplus_{i=1}^r S_i^{\,\oplus\dim\operatorname{Hom}_{U_F}(M,S_i)}.
\]
Equivalently, the socle is the sum of the images of all maps from
simple objects of the block, while the radical is the intersection
of the kernels of all maps onto its simple objects.  The higher
socle and radical layers are obtained by iterating these two
operations.  The explicit formulas in
Proposition~\ref{prop:four-parameter-family} give these layers
for the four-parameter family constructed above.

The category $\mathcal R$ has no nonzero projective objects.  This
also explains why projective covers cannot be constructed inside
$\mathcal R$, despite the finite-dimensionality of its first
extension spaces.

\begin{proposition}\label{prop:no-projectives-R}
For every nonzero object $P\in\mathcal R$, there is a nonsplit
self-extension
\[
 0\longrightarrow P\longrightarrow E\longrightarrow P
 \longrightarrow0.
\]
Consequently, $\mathcal R$ has no nonzero projective objects and
no projective covers of its simple objects.
\end{proposition}

\begin{proof}
By Proposition~\ref{prop:R-objects-finite-free-A}, the underlying
$A$-module of $P$ is free of some finite positive rank $r$.
Use the decomposition
\[
 U_F\cong\mathcal D(A)\otimes_{\mathbb C}\mathbb C[Z_0,Z_1]
\]
from Proposition~\ref{prop:localized-algebra-as-differential-operators}.
On the vector space $E=P\oplus P$, let $\mathcal D(A)$ and $Z_1$
act diagonally, and let $Z_0$ act by
\[
 Z_0\big|_E=
 \begin{pmatrix}
  Z_0\big|_P&I_P\\
  0&Z_0\big|_P
 \end{pmatrix}.
\]
Since $Z_0$ is central and the off-diagonal map is the identity,
these formulas define a $U_F$-module.  They give an exact sequence
\[
 0\longrightarrow P\overset{i}{\longrightarrow}E
 \overset{\pi}{\longrightarrow}P\longrightarrow0,
 \qquad i(p)=(p,0),\quad \pi(p,q)=q.
\]
As an extension of two objects of $\mathcal R$, its middle term
belongs to $\mathcal R$.

Suppose that the sequence splits.  A $U_F$-linear section of
$\pi$ must commute with multiplication by every element of $A$;
therefore it has the form
\[
 s(p)=(T(p),p)
\]
for an $A$-linear endomorphism $T$ of $P$.  The condition that $s$
commute with $Z_0$ gives
\[
 Z_0T+I_P=T Z_0,
 \qquad\text{or equivalently}\qquad
 T Z_0-Z_0T=I_P.
\]
Choose an $A$-basis of the free module $P$.  Taking the matrix
trace over the commutative ring $A$ yields
\[
 0=\operatorname{tr}(T Z_0-Z_0T)
   =\operatorname{tr}(I_P)=r,
\]
which is impossible because $r>0$ and $A$ has characteristic zero.
Thus the extension is nonsplit.

If $P$ were projective, the epimorphism $\pi:E\to P$ would split.
The contradiction proves that no nonzero object of $\mathcal R$
is projective.  In particular, no simple object has a projective
cover in $\mathcal R$.
\end{proof}

Since the contragredient duality of
Theorem~\ref{thm:contragredient-duality-R} is an exact
contravariant equivalence, it interchanges projective and
injective objects.  Hence $\mathcal R$ has no nonzero injective
objects either.

The absence of projectives in $\mathcal R$ should be distinguished
from the existence of projective resolutions in the ambient
category $U_F\text{-}\mathrm{Mod}$.  The latter are available (and
are used in the ambient higher-extension calculation), but their
terms are not finite-length objects of $\mathcal R$.

\subsection{Length-three indecomposables in two-simple blocks}
\label{subsec:length-three-two-simple-blocks}

Let $\mathcal B$ be a two-simple block, and denote its two
nonisomorphic simple objects by $S$ and $T$.  By
Theorem~\ref{thm:complete-Ext1-classification},
\[
 \operatorname{Ext}^1(S,S)\cong\mathbb C^4,\qquad
 \operatorname{Ext}^1(T,T)\cong\mathbb C^4,\qquad
 \operatorname{Ext}^1(S,T)\cong\operatorname{Ext}^1(T,S)\cong\mathbb C.
\]
Here and below $\operatorname{Ext}^1(Q,R)$ parametrizes extensions
$0\to R\to E\to Q\to0$.

We first construct all the length-three indecomposables in which the
socle is semisimple of length two and the top is simple, with one copy
of each simple in the socle.

\begin{proposition}\label{prop:length-three-two-simple-semisimple-socle}
For each $Q\in\{S,T\}$, consider extensions
\[
 0\longrightarrow S\oplus T\longrightarrow E\longrightarrow Q
 \longrightarrow0.
\]
Write their classes according to
\[
 \operatorname{Ext}^1(Q,S\oplus T)
 \cong\operatorname{Ext}^1(Q,S)\oplus
       \operatorname{Ext}^1(Q,T).
\]
If both components of the extension class are nonzero, then $E$ is
indecomposable and
\[
 \operatorname{soc}E=\operatorname{rad}E=S\oplus T,
 \qquad \operatorname{top}E=Q.
\]
For $Q=S$, these indecomposable middle terms, up to isomorphism, are
parametrized by
\[
 \mathbb P\bigl(\operatorname{Ext}^1(S,S)\bigr)\cong\mathbb P^3;
\]
for $Q=T$, they are parametrized by
$\mathbb P(\operatorname{Ext}^1(T,T))\cong\mathbb P^3$.
Thus each choice of the simple top gives a $\mathbb P^3$-family
with Loewy diagram
\[
 \begin{array}{c}Q\\[-1mm]\hline S\oplus T\end{array}.
\]
Conversely, every indecomposable length-three object in $\mathcal B$
whose socle is $S\oplus T$ and whose top is simple is obtained in
this way.
\end{proposition}

\begin{proof}
Put $B=S\oplus T$.  If both components of the extension class are
nonzero, the extension is nonsplit.  Any simple submodule of $E$ not
contained in $B$ would map isomorphically onto $Q$, thereby splitting
the quotient map.  Hence $\operatorname{soc}E=B$.

Suppose that $E=E_1\oplus E_2$ is a nontrivial decomposition.
If both summands had nonzero image in $E/B\cong Q$, both would map
epimorphically onto $Q$.  Since $E$ has length three, one of the two
summands would then have length one; its map to $Q$ would be an
isomorphism and would split the quotient map.  This contradicts the
nonsplitting of the extension.  Hence one summand maps onto $Q$ and
the other maps to zero.  The latter is a nonzero direct summand
contained in $B=S\oplus T$, and so is a direct sum of some of the
simple summands of $B$.  This would make the corresponding component
of the extension class zero, contrary to the hypothesis.  Thus $E$
is indecomposable.
Since $B$ is its socle and the quotient $E/B$ is simple, any maximal
submodule different from $B$ would give a simple quotient whose map
restricts nontrivially to one of the summands of $B$; that restriction
would split off that summand.  This is impossible by the same
argument.  Hence $B$ is the unique maximal submodule,
$\operatorname{rad}E=B$, and the asserted Loewy structure follows.

For $Q=S$, the extension space is
$\mathbb C^4\oplus\mathbb C$.  The automorphism group of $B$ is
$(\mathbb C^\times)^2$, acting independently by scalars on its two
summands, while $\operatorname{Aut}(Q)=\mathbb C^\times$ acts by a
common scalar.  On the locus where both components are nonzero, the
one-dimensional second component can be normalized, and the first
component is determined up to nonzero scalar.  Thus the orbits are
parametrized by $\mathbb P(\mathbb C^4)=\mathbb P^3$.  The argument
for $Q=T$ is identical, with the two summands interchanged.

Finally, any module with the socle and top specified in the statement
fits into such an exact sequence.  Indecomposability forces both
components to be nonzero, since a zero component splits off the
corresponding simple summand of the socle.  This proves the converse.
\end{proof}

The exact contragredient duality of
Theorem~\ref{thm:contragredient-duality-R} interchanges $S$ and $T$
and reverses socles and tops.  Applying it to the preceding
proposition gives two further $\mathbb P^3$-families: modules with
simple socle $S$ (respectively $T$) and semisimple top $S\oplus T$.
Their Loewy diagrams are
\[
 \begin{array}{c}S\oplus T\\[-1mm]\hline T\end{array},
 \qquad
 \begin{array}{c}S\oplus T\\[-1mm]\hline S\end{array},
\]
respectively.  These are not isomorphic to the preceding families,
since their socles have different composition length.

For completeness, the other possible semisimple socles of length two
can also be disposed of.  If the socle is $S^{\oplus2}$ and the top
is $T$, then the extension class belongs to
\[
 \operatorname{Ext}^1(T,S^{\oplus2})\cong\mathbb C^2.
\]
The diagonal action of $\operatorname{GL}_2(\mathbb C)$ on this
space sends every nonzero vector to one supported on a single copy
of $S$.  The corresponding extension therefore splits as the direct
sum of a nonsplit length-two extension of $T$ by $S$ and a remaining
copy of $S$.  The same applies with $S,T$ interchanged.  Thus these
cases yield no additional indecomposables.  When all three composition factors are isomorphic, the module belongs
to the one-simple subcategory already described by
Theorem~\ref{thm:one-simple-block-equivalence}.  If the socle and top
are isomorphic but the middle factor is the other simple, the module
is one of the alternating uniserial cases treated below.

We have therefore reduced the remaining mixed-composition-factor
case to the existence of alternating uniserial modules.  The following
proposition establishes that these modules do exist.

\begin{proposition}\label{prop:alternating-uniserial-length-three}
Let
\[
 S=\Delta_F(\lambda,b),\qquad
 T=\Delta_F(-\lambda-4,-b),
\]
where $b\ne0$ and $n=\lambda+2\in\mathbb Z$.  There exists an
indecomposable uniserial object $E\in\mathcal R$ of composition
length three such that
\[
 \operatorname{soc}E\cong S,\qquad
 \operatorname{rad}E/\operatorname{soc}E\cong T,
 \qquad \operatorname{top}E\cong S.
\]
The analogous assertion holds with $S$ and $T$ interchanged.
\end{proposition}

\begin{proof}
Choose a nonsplit extension
\[
 0\longrightarrow S\longrightarrow E_2
 \longrightarrow T\longrightarrow0.
\]
We seek an extension
\[
 0\longrightarrow E_2\longrightarrow E
 \longrightarrow S\longrightarrow0
\]
whose pushout along the quotient map $E_2\to T$ is nonsplit.

The obstruction to lifting a class in $\operatorname{Ext}^1(S,T)$
to $\operatorname{Ext}^1(S,E_2)$ is its Yoneda product with the
class of the extension defining $E_2$.  We calculate this product
in the ambient category of $U_F$-modules.  By the
Koszul resolution for the two commuting differential operators
$D$ and $Y$, the product of classes represented by
$(H_1,K_1)$ and $(H_2,K_2)$ in the complex of
Proposition~\ref{prop:Ext1-differential-operator-part} is represented,
up to the conventional overall sign, by
\[
 H_1K_2-K_1H_2
\]
in degree two.  This is the exterior product in the rank-two
Koszul complex.

Put $n=\lambda+2$.  For the extension from $S$ to $T$ the parameter
$\alpha=\lambda_T-\lambda_S$ is $-2n$, and the parameter
$\beta=b_T-b_S$ is $-2b$.  Proposition~\ref{prop:Ext1-differential-operator-dimension}
therefore gives the representative
\[
 (H_1,K_1)=(0,y^{-n}t^{-1}).
\]
For the reverse extension from $T$ to $S$, the corresponding
representative is
\[
 (H_2,K_2)=(0,y^nt^{-1}).
\]
Both first components vanish, so their exterior product is zero.
Thus the Yoneda product vanishes in
$\operatorname{Ext}^2_{\mathcal D(A)}(M(S),M(S))$.
There is no additional contribution from the central polynomial
factor: the cross Hom space
$\operatorname{Hom}_{\mathcal D(A)}(M(S),M(T))$ is zero, so the
cross-extension classes have no central-factor components.
Consequently the Yoneda product also vanishes in
$\operatorname{Ext}^2_{U_F}(S,S)$.

The long exact sequence associated with
$0\to S\to E_2\to T\to0$ now shows that the map
\[
 \operatorname{Ext}^1_{U_F}(S,E_2)
 \longrightarrow \operatorname{Ext}^1_{U_F}(S,T)
\]
is surjective.  Choose a lift of the nonzero cross-extension class.
Its pushout to $T$ is nonsplit by construction.  Let $E$ be the
middle term of the resulting extension.  Since $\mathcal R$ is
closed under extensions, $E$ belongs to $\mathcal R$.

It remains to prove that $E$ is uniserial.  Let $N$ be a nonzero
proper submodule of $E$.  If $N\subseteq E_2$, then the uniseriality
of $E_2$ implies that $N=S$ or $N=E_2$.
Suppose that $N$ maps onto the quotient $S$.  The intersection
$N\cap E_2$ is a submodule of the length-two uniserial module
$E_2$, hence is $0$, $S$, or $E_2$.  The first possibility would
split $E\to S$.  If $N\cap E_2=S$, then the image of $N$ in the
pushout extension along $E_2\to T$ gives a section of that
pushout, contradicting its nonsplitting.  The last possibility
implies $N=E$.  Thus the only submodules are
\[
 0,\qquad S,\qquad E_2,\qquad E,
\]
so $E$ is uniserial with the asserted socle, radical, and top.
The reverse orientation is obtained by interchanging $S$ and $T$.
\end{proof}

\subsection{One-simple blocks and their representation type}
\label{subsec:one-simple-blocks}

We first isolate the part of a block generated by a single simple
object.  For a simple object $S\in\mathcal R$, let
\[
 \mathcal R(S)=\{M\in\mathcal R:
       \text{every composition factor of $M$ is isomorphic to $S$}\}.
\]
This is a full Serre subcategory of $\mathcal R$.  If $S$ is the
unique simple object in its block, then $\mathcal R(S)$ is precisely
that one-simple block.  Even when $S$ belongs to a two-simple block,
$\mathcal R(S)$ is a useful one-simple Serre subcategory of that
block.

The four-parameter construction of
Proposition~\ref{prop:four-parameter-family} describes not merely
a family of objects in $\mathcal R(S)$: it describes all of them.
The reason is a normal-form property for unipotent algebraic
connections on the two-dimensional algebraic torus.

\begin{lemma}\label{lem:unipotent-connection-normal-form}
Let $A=\mathbb C[t^{\pm1},y^{\pm1}]$, let $V$ be a finite-dimensional
complex vector space, and let $\mathfrak u\subseteq\operatorname{End}_{\mathbb C}(V)$
be the algebra of strictly upper triangular matrices with respect
to some flag of $V$.  Suppose that
\[
 \nabla=d+\Omega,\qquad
 \Omega\in\Omega_A^1\otimes_{\mathbb C}\mathfrak u,
\]
is a flat algebraic connection on $A\otimes_{\mathbb C}V$.
Then there is a gauge transformation
$g\in 1+A\otimes\mathfrak u$ and two commuting nilpotent
endomorphisms $N_1,N_2\in\mathfrak u$ such that
\[
 g^{-1}\nabla g
 =d-N_1\,d\log y-N_2\,d\log t.
\]
\end{lemma}

\begin{proof}
Write $\mathfrak u^r$ for the $r$-th power of the nilpotent
associative algebra $\mathfrak u$.  The algebraic de Rham
cohomology of the two-dimensional torus is
\[
 H^1_{\mathrm{dR}}(A)
 =\mathbb C[d\log y]\oplus\mathbb C[d\log t],
 \qquad
 H^2_{\mathrm{dR}}(A)
 =\mathbb C[d\log y\wedge d\log t].
\]
We normalize the connection successively modulo the powers of
$\mathfrak u$.  Suppose, at the $r$-th step, that after a gauge
transformation it has the form
\[
 \Omega=-N_1d\log y-N_2d\log t+\eta,
 \qquad \eta\in\Omega_A^1\otimes\mathfrak u^r,
 \qquad [N_1,N_2]\in\mathfrak u^r.
\]
This holds initially with $N_1=N_2=0$ and $r=1$.
Modulo $\mathfrak u^{r+1}$, the flatness equation
$d\Omega+\Omega\wedge\Omega=0$ becomes
\[
 d\eta+[N_1,N_2]d\log y\wedge d\log t=0.
\]
The second term represents a class in $H^2_{\mathrm{dR}}(A)\otimes
(\mathfrak u^r/\mathfrak u^{r+1})$.  Since the displayed
cohomology class is zero only when its coefficient is zero, we
obtain
\[
 [N_1,N_2]\in\mathfrak u^{r+1},
 \qquad d\eta=0\pmod{\mathfrak u^{r+1}}.
\]
The description of $H^1_{\mathrm{dR}}(A)$ now gives, modulo
$\mathfrak u^{r+1}$,
\[
 \eta=C_1d\log y+C_2d\log t+d\phi
\]
for some $C_1,C_2\in\mathfrak u^r/\mathfrak u^{r+1}$ and
$\phi\in A\otimes(\mathfrak u^r/\mathfrak u^{r+1})$.
Absorb $C_1,C_2$ into $N_1,N_2$, respectively, and apply the
gauge transformation $1-\phi$.  Modulo $\mathfrak u^{r+1}$
this removes the exact term $d\phi$, while its commutator with
the constant part of the connection lies in
$\Omega_A^1\otimes\mathfrak u^{r+1}$.  We have therefore achieved
the same form with the error in $\Omega_A^1\otimes\mathfrak u^{r+1}$
and with $[N_1,N_2]\in\mathfrak u^{r+1}$.

Since $\mathfrak u$ is nilpotent, this process terminates.  At the
last step the error and the commutator vanish.  The resulting
$N_1,N_2$ commute and are nilpotent, and the asserted normal form
follows.
\end{proof}

\begin{theorem}\label{thm:one-simple-block-equivalence}
Fix $S=\Delta_F(\lambda,b)$ and put
\[
 \chi_0=\frac{b^2}{2},\qquad \chi_1=(\lambda+2)b,
 \qquad P_4=\mathbb C[u_1,u_2,u_3,u_4],\qquad
 \mathfrak m=(u_1,u_2,u_3,u_4).
\]
Let $\mathsf{mod}^{\mathrm{fd}}_{\mathfrak m}(P_4)$ denote the
category of finite-dimensional $P_4$-modules annihilated by some
power of $\mathfrak m$.  Equivalently, its objects are finite-dimensional
vector spaces equipped with four pairwise commuting nilpotent
endomorphisms.  The functor
\[
 \Phi:\mathsf{mod}^{\mathrm{fd}}_{\mathfrak m}(P_4)
       \longrightarrow\mathcal R(S)
\]
of Proposition~\ref{prop:four-parameter-family} is an equivalence
of abelian categories.  In particular, if $S$ belongs to a
one-simple block, that block is equivalent to
$\mathsf{mod}^{\mathrm{fd}}_{\mathfrak m}(P_4)$.
\end{theorem}

\begin{proof}
The functor is exact and fully faithful by
Proposition~\ref{prop:four-parameter-family}; it remains to prove
that it is essentially surjective.

Let $M\in\mathcal R(S)$.  By
Proposition~\ref{prop:R-objects-finite-free-A}, $M$ is a finite
free $A$-module.  Choose a composition series of $M$.  Each
successive quotient is isomorphic to $S$, and each short exact
sequence in this filtration splits as a sequence of $A$-modules,
since its quotient is free of rank one over $A$.  We may therefore
choose an $A$-basis adapted to the filtration.

Through the decomposition
\[
 U_F\cong\mathcal D(A)\otimes\mathbb C[z_0,z_1],
\]
the $\mathcal D(A)$-action is an integrable connection.  Tensoring
with the inverse of the rank-one connection underlying $S$ makes
each successive quotient the trivial connection.  In the adapted
basis, the resulting connection matrix is strictly upper
triangular.  Apply the normal-form lemma to this twisted connection
and then restore the rank-one twist.  The resulting $A$-linear
change of basis puts the $\mathcal D(A)$-action in the form
\[
 h=\lambda-2D+2N_1,
 \qquad
 \bar h=b-2Y+2t^{-1}N_2,
\]
where $N_1,N_2$ are commuting nilpotent constant matrices.
Here $D=y\partial_y$ and $Y=\partial_t$, as in
Proposition~\ref{prop:localized-algebra-as-differential-operators}.

The operators
\[
 T_0=Z_0-\chi_0 I_M,
 \qquad T_1=Z_1-\chi_1 I_M
\]
are nilpotent, because they act by zero on every composition
factor of $M$.  They commute with $\mathcal D(A)$, since $Z_0,Z_1$
are central in $U_F$.  To see explicitly that these horizontal endomorphisms are
constant, write $T$ for the matrix of such an endomorphism.  The
commutation with $h,\bar h$ gives
\[
 D(T)=N_1T-TN_1,\qquad
 Y(T)=t^{-1}(N_2T-TN_2).
\]
Expand $T=\sum_{r,m}y^rt^mT_{r,m}$.  Since the commutator
operators induced by the nilpotent matrices $N_1,N_2$ are
nilpotent, the first equation forces all terms with $r\ne0$
to vanish, and the second forces all terms with $m\ne0$ to
vanish.  The remaining constant term commutes with $N_1,N_2$.
Thus $T_0,T_1$ are represented by constant nilpotent matrices
$N_3,N_4$.  They commute with one another and with $N_1,N_2$,
since $Z_0,Z_1$ are central.

We have therefore obtained four pairwise commuting nilpotent
endomorphisms $N_1,N_2,N_3,N_4$ of the multiplicity space.  The
resulting $P_4$-module $V$ satisfies $M\cong\Phi(V)$, proving
essential surjectivity.
\end{proof}

The theorem gives an exact description of a one-simple block, but
it also shows why a complete classification of its indecomposable
objects should not be expected to be a small list.  Indeed, the
category of finite-dimensional modules over $P_4$ supported at
$\mathfrak m$ is wild.  We include an explicit representation
embedding to make the meaning of this assertion precise.  Here a
representation embedding means an exact faithful functor which
preserves indecomposable objects and reflects isomorphism classes.

\begin{proposition}\label{prop:wildness-one-simple-block}
For every simple object $S\in\mathcal R$, the category $\mathcal R(S)$
contains a representation embedding of the category of finite-dimensional
modules over the free associative algebra $\mathbb C\langle X,Y\rangle$.
Consequently, every block of $\mathcal R$ has wild representation
type, including every one-simple block.
\end{proposition}

\begin{proof}
An object of the category of finite-dimensional
$\mathbb C\langle X,Y\rangle$-modules is a finite-dimensional vector
space $V$ equipped with two arbitrary endomorphisms $A,B$.
Associate to it the vector space $\widetilde V=V\oplus V$ and
four endomorphisms
\[
 N_1=\begin{pmatrix}0&0\\ A&0\end{pmatrix},\qquad
 N_2=\begin{pmatrix}0&0\\ B&0\end{pmatrix},\qquad
 N_3=\begin{pmatrix}0&0\\ I_V&0\end{pmatrix},\qquad
 N_4=0.
\]
All products $N_iN_j$ are zero.  Hence these operators define a
finite-dimensional $P_4$-module annihilated by $\mathfrak m^2$.
A morphism $P:V\to V'$ intertwining $A,B$ is sent to
$P\oplus P$; this defines an additive exact faithful functor.

Conversely, let
\[
 F=\begin{pmatrix}P&Q\\ R&T\end{pmatrix}:\widetilde V\longrightarrow
 \widetilde V'
\]
be a morphism of the resulting $P_4$-modules.  The relation
$FN_3=N_3'F$ gives $Q=0$ and $T=P$.  The relations for $N_1,N_2$
then give
\[
 PA=A'P,\qquad PB=B'P.
\]
Thus an isomorphism of the constructed $P_4$-modules exists if
and only if $(V,A,B)$ and $(V',A',B')$ are isomorphic as
$\mathbb C\langle X,Y\rangle$-modules.

It remains to check preservation of indecomposability.  An
idempotent endomorphism of $\widetilde V$ commuting with all $N_i$
has the form
\[
 E=\begin{pmatrix}P&0\\ R&P\end{pmatrix},
 \qquad P^2=P,
 \qquad RP+PR=R.
\]
The form of $E$ follows from the same calculation.  If $(V,A,B)$ is indecomposable,
its endomorphism algebra has no idempotents other than $0,I$;
therefore $P=0$ or $P=I$.  The last displayed relation then
forces $R=0$.  Hence $E=0$ or $E=I$, and the constructed
$P_4$-module is indecomposable.  We have a representation
embedding, so the finite-dimensional $P_4$-modules supported at
$\mathfrak m$ form a wild category.

By Theorem~\ref{thm:one-simple-block-equivalence}, this wild
category embeds in $\mathcal R(S)$.  Every block contains at least
one simple object $S$, and $\mathcal R(S)$ is a full Serre
subcategory of the block containing it.  Thus every block of
$\mathcal R$ is wild.
\end{proof}

Wildness does not mean that no individual indecomposable families
can be described.  It means that the general classification already
contains the problem of classifying pairs of arbitrary matrices up
to simultaneous similarity.  For the purposes of this paper, it is
therefore more useful to describe selected natural classes of
indecomposable objects than to claim a complete classification.
The length-two indecomposables and the uniserial families constructed
above are two such classes.  More explicitly, for a nonzero vector
$c=(c_1,c_2,c_3,c_4)\in\mathbb C^4$ and a single nilpotent Jordan
block $J_n$ of size $n$, take
\[
 N_i=c_iJ_n,\qquad i=1,2,3,4.
\]
The corresponding object is uniserial, since the operators $N_i$
generate the same chain of subspaces as $J_n$.  Its radical and
socle filtrations are
\[
 \operatorname{rad}^k\Phi(V)=A\otimes J_n^kV,
 \qquad
 \operatorname{soc}^k\Phi(V)=A\otimes\ker J_n^k.
\]
For fixed $n\ge2$, the isomorphism class in this family depends
exactly on the projective point $[c_1:c_2:c_3:c_4]\in\mathbb P^3$.
Thus we obtain explicit $\mathbb P^3$-families of uniserial
indecomposables of every finite Loewy length.

\section{Summary and further directions}

In this paper we have studied a category of modules over
the Ore localization $U_F$ of the universal enveloping
algebra of the Takiff algebra of $\mathfrak{sl}_2$, where
both negative-root generators $f$ and $\bar f$ are
invertible. The category $\mathcal R$ is defined as the
smallest full subcategory of $U_F$-Mod containing all
localized Verma modules and closed under submodules,
quotients, finite direct sums, and extensions. We have
shown that it is precisely the Serre subcategory consisting
of finite-length modules whose composition factors are
localized Verma modules.

The localized Verma modules are simple, and the localized
algebra admits a realization in terms of differential
operators on the algebraic two-dimensional torus together
with two polynomial central variables. This description
makes it possible to obtain a complete classification of
extensions between simple objects. In particular, the
self-extension space of every simple object is
four-dimensional, whereas nonzero extensions between
nonisomorphic simple objects occur only for the specific
parameter pairs described in
Theorem~\ref{thm:complete-Ext1-classification}.

We have also investigated the structure of indecomposable
objects. Nonsplit extensions of simple objects are
uniserial, and uniserial indecomposable modules exist in
arbitrarily large finite lengths. In two-simple blocks we
constructed and described several families of
length-three indecomposable modules, including alternating
uniserial modules. The contragredient duality gives an
exact contravariant equivalence of $\mathcal R$ and
interchanges the corresponding socle and top structures.
We further established that $\mathcal R$ has no nonzero
projective or injective objects. Finally, every block
contains a representation embedding of the category of
finite-dimensional modules over the free associative
algebra in two generators. In particular, every block
has wild representation type.

The category $\mathcal R$ constructed here is not the only
possible choice of a representation-theoretic setting for
the localized Takiff algebra. One may also ask whether
there is a natural category in which finite-dimensional
weight spaces are required from the outset, rather than
allowing the infinite-dimensional weight spaces occurring
in the present construction. There is, however, an
obstruction to imposing this condition on modules over
the particular localization $U_F$ considered in this
paper. Indeed, put
\[
t=f\bar f^{-1}\in U_F.
\]
The defining commutation relations give
\[
[h,t]=0,\qquad [\bar h,t]=-2.
\]
Consequently, every $h$-weight space of a $U_F$-module
is stable under both $t$ and $\bar h$. If such a weight
space were finite-dimensional and nonzero, taking the
trace of the second commutator relation on it would give
$0=-2\dim V$, a contradiction. Thus no nonzero
$U_F$-module can have finite-dimensional $h$-weight
spaces.

This observation suggests that a category with
finite-dimensional weight spaces, if one wishes to
develop such a theory, should be based on a different
choice of localization, or possibly on a category of
modules over the original enveloping algebra with
suitable finiteness conditions, rather than on the
simultaneous inversion of $f$ and $\bar f$. The
construction and representation theory of such a
category constitute a separate problem, which we intend
to investigate elsewhere.

\section{Appendix}

\vspace{.25in}

\subsection{Ore conditions}

\begin{lemma}\label{lem:ore-binomial}
For every $a\in U$ and $n\geq0$,
\[
f^n a=\sum_{k=0}^n\binom nk
(\operatorname{ad}f)^k(a)f^{n-k},
\qquad
a f^n=\sum_{k=0}^n(-1)^k\binom nk
f^{n-k}(\operatorname{ad}f)^k(a).
\]
The analogous identities hold with $f$ replaced by $\overline f$.
\end{lemma}

\begin{proof}
The first identity follows by induction on $n$ from
$f a=a f+[f,a]$. The second follows by induction from
$a f=f a-[f,a]$. The same arguments apply to $\overline f$.
\end{proof}

\begin{proposition}\label{prop:ore-F}
The multiplicative set $F$ satisfies both the left and the right
Ore conditions in $U$.
\end{proposition}

\begin{proof}
Fix $a\in U$. By local nilpotence, choose $r,s\geq0$ such that
\[
(\operatorname{ad}f)^{r+1}(a)=0,
\qquad
(\operatorname{ad}\overline f)^{s+1}(a)=0.
\]
The derivations $\operatorname{ad}f$ and
$\operatorname{ad}\overline f$ commute, because
$[f,\overline f]=0$. Hence
\[
(\operatorname{ad}f)^k
(\operatorname{ad}\overline f)^\ell(a)=0
\quad\text{if }k>r\text{ or }\ell>s.
\]

For integers $p,q\geq0$, apply the first identity of
Lemma~\ref{lem:ore-binomial} successively to obtain
\[
f^{p+r}\overline f^{\,q+s}a
=
\sum_{k=0}^{r}\sum_{\ell=0}^{s}
\binom{p+r}{k}\binom{q+s}{\ell}
(\operatorname{ad}f)^k
(\operatorname{ad}\overline f)^\ell(a)
f^{p+r-k}\overline f^{\,q+s-\ell}.
\]
Since $f$ and $\overline f$ commute, every term on the right
has $f^p\overline f^{\,q}$ as a right factor. Thus there is
$b\in U$ such that
\[
(f^{p+r}\overline f^{\,q+s})a
=b(f^p\overline f^{\,q}).
\]
This is the left Ore condition.

For the right Ore condition, use the second identity of
Lemma~\ref{lem:ore-binomial} successively. It gives
\[
a f^{p+r}\overline f^{\,q+s}
=
\sum_{k=0}^{r}\sum_{\ell=0}^{s}
(-1)^{k+\ell}
\binom{p+r}{k}\binom{q+s}{\ell}
f^{p+r-k}\overline f^{\,q+s-\ell}
(\operatorname{ad}\overline f)^\ell
(\operatorname{ad}f)^k(a).
\]
Every term on the right has $f^p\overline f^{\,q}$ as a left
factor, since $f$ and $\overline f$ commute. Consequently there
is $c\in U$ such that
\[
a(f^{p+r}\overline f^{\,q+s})
=(f^p\overline f^{\,q})c.
\]
This is the right Ore condition.
\end{proof}

\subsection{Invariant symmetric bilinear forms on the Takiff algebra}

We first determine all invariant symmetric bilinear forms on the
six-dimensional Lie algebra $\mathfrak g$. (The Ore localization
$U_F$ is an associative algebra; the invariant forms considered here
are Lie-algebra forms on $\mathfrak g$, and their associated central
Casimir elements are then viewed in $U_F$ through the canonical
embedding $U\hookrightarrow U_F$.)

Let $\mathfrak s=\mathfrak{sl}_2$ and let $\kappa$ be its invariant
symmetric bilinear form normalized by
\[
\kappa(h,h)=2,\qquad \kappa(e,f)=1,
\]
with all other pairings of basis elements equal to zero, except those
forced by symmetry. Write $\bar x=x\otimes\varepsilon$ for
$x\in\mathfrak s$, so that
$\mathfrak g=\mathfrak s\oplus\bar{\mathfrak s}$ and
$[x,y]=[x,y]_{\mathfrak s}$,
$[x,\bar y]=\overline{[x,y]_{\mathfrak s}}$, and
$[\bar x,\bar y]=0$.

\begin{proposition}\label{prop:invariant-symmetric-forms-Takiff}
Every invariant symmetric bilinear form $B$ on $\mathfrak g$ is
uniquely of the form
\[
\begin{aligned}
B(x,y)&=a\,\kappa(x,y),\\
B(x,\bar y)&=B(\bar y,x)=b\,\kappa(x,y),\\
B(\bar x,\bar y)&=0,
\end{aligned}
\qquad x,y\in\mathfrak{sl}_2,
\]
for some $a,b\in\mathbb C$. Conversely, every pair
$(a,b)\in\mathbb C^2$ defines an invariant symmetric bilinear form
by these formulas. In particular, its nonzero pairings on the given
Chevalley basis are
\[
\begin{gathered}
B(h,h)=2a,\qquad B(e,f)=a,\\
B(h,\bar h)=2b,\qquad
B(e,\bar f)=B(f,\bar e)=b,
\end{gathered}
\]
together with the pairings obtained by symmetry; all other basis
pairings vanish. The form $B$ is nondegenerate if and only if
$b\ne0$.
\end{proposition}

\begin{proof}
Regard $\mathfrak g=\mathfrak s\oplus\bar{\mathfrak s}$ as a module
for the unbarred subalgebra $\mathfrak s$. Both summands are copies
of the adjoint simple $\mathfrak s$-module. Invariance of $B$ under
$\mathfrak s$ therefore implies, by the uniqueness up to scalar of
an invariant pairing on the adjoint module, that there are constants
$a,b,c\in\mathbb C$ such that
\[
B(x,y)=a\kappa(x,y),\qquad
B(x,\bar y)=b\kappa(x,y),\qquad
B(\bar x,\bar y)=c\kappa(x,y).
\]
Symmetry determines the pairing in the opposite order. Applying
invariance to $\bar x,\bar y,z$, where $x,y,z\in\mathfrak s$,
gives
\[
0=B([\bar x,\bar y],z)
 =B(\bar x,[\bar y,z])
 =c\,\kappa(x,[y,z]).
\]
Since $[\mathfrak s,\mathfrak s]=\mathfrak s$ and $\kappa$ is
nondegenerate, this forces $c=0$.

Conversely, the displayed formulas with $c=0$ are invariant.
Indeed, invariance when all three arguments are unbarred, or when
exactly one argument is barred, reduces to invariance of $\kappa$;
when at least two arguments are barred, both sides vanish. This
proves the classification.

Relative to the decomposition
$\mathfrak g=\mathfrak s\oplus\bar{\mathfrak s}$, the matrix of
$B$ is the tensor product of the matrix
\[
\begin{pmatrix}a&b\\ b&0\end{pmatrix}
\]
with the matrix of $\kappa$. Since $\kappa$ is nondegenerate, $B$
is nondegenerate precisely when $-b^2\ne0$, that is, when $b\ne0$.
\end{proof}

For $b\ne0$, let $C_B$ denote the quadratic Casimir element
associated with $B$, defined using a basis of $\mathfrak g$ and its
$B$-dual basis. The inverse of the coefficient matrix of $B$ on the
two copies of $\mathfrak{sl}_2$ is
\[
\begin{pmatrix}a&b\\ b&0\end{pmatrix}^{-1}
=\begin{pmatrix}0&b^{-1}\\ b^{-1}&-ab^{-2}\end{pmatrix}.
\]
Using the $\kappa$-dual basis $\{f,e,h/2\}$ to $\{e,f,h\}$, the
corresponding quadratic Casimir is
\begin{equation}\label{eq:Casimir-from-invariant-form-Takiff}
C_B=\frac{1}{b}Z_1-\frac{a}{b^2}Z_0,
\end{equation}
where
\[
\begin{aligned}
Z_0&=\frac12\bar h^2+2\bar e\bar f,\\
Z_1&=\frac12(h\bar h+\bar h h)
       +e\bar f+\bar f e+f\bar e+\bar e f.
\end{aligned}
\]
In particular, $C_B$ is central in $U$, and its image is central in
$U_F$. Formula~\eqref{eq:Casimir-from-invariant-form-Takiff}
identifies the quadratic Casimirs arising from all nondegenerate
invariant symmetric forms in terms of the central elements already
used in Proposition~\ref{prop:localized-algebra-as-differential-operators}.

\subsection{Anti-involutions compatible with the differential-operator decomposition}

We use the isomorphism
\[
U_F\cong\mathcal D(A)\otimes_{\mathbb C}\mathbb C[z_0,z_1]
\]
from Proposition~\ref{prop:localized-algebra-as-differential-operators}.
Recall that
\[
A=\mathbb C[x^{\pm1},y^{\pm1}],\qquad
D=x\frac{\partial}{\partial x}+y\frac{\partial}{\partial y},
\qquad
Y=y\frac{\partial}{\partial x},
\]
and that $D$ and $Y$ commute. By an anti-involution we mean a
$\mathbb C$-linear anti-automorphism of order two.

\begin{proposition}\label{prop:general-anti-involutions-UF}
Let $\tau$ be an anti-involution of $U_F$ which preserves the two
factors $\mathcal D(A)$ and $\mathbb C[z_0,z_1]$, fixes $A$
pointwise, and induces multiplication by $-1$ on the order-one
symbols $\operatorname{Der}(A)\cong\mathcal D(A)_{\leq1}/A$.
Then there are unique elements $u,v\in A$ and a unique involutive
algebra automorphism $\sigma$ of $\mathbb C[z_0,z_1]$ such that
\begin{equation}\label{eq:general-anti-involution-UF}
\tau(a)=a,\qquad
\tau(D)=-D+u,\qquad
\tau(Y)=-Y+v,\qquad
\tau(P(z_0,z_1))=\sigma(P(z_0,z_1)),
\end{equation}
for $a\in A$ and $P\in\mathbb C[z_0,z_1]$. The necessary and
sufficient condition on $u,v$ is
\begin{equation}\label{eq:anti-involution-uv-condition}
D(v)=Y(u).
\end{equation}
Conversely, any such $u,v,\sigma$ define an anti-involution of
$U_F$ by \eqref{eq:general-anti-involution-UF}.
\end{proposition}

\begin{proof}
Since $\tau$ fixes $A$ and reverses products, applying it to
$[D,a]=D(a)$ gives
\[
a\tau(D)-\tau(D)a=D(a),
\]
so $[\tau(D),a]=-D(a)$. Hence $\tau(D)+D$ commutes with every
$a\in A$. The centralizer of $A$ in $\mathcal D(A)$ is $A$;
therefore $\tau(D)=-D+u$ for a unique $u\in A$. The same argument
with $Y$ gives $\tau(Y)=-Y+v$ for a unique $v\in A$.
Applying $\tau$ to $[D,Y]=0$ yields
\[
0=[\tau(Y),\tau(D)]=D(v)-Y(u),
\]
which proves the necessity of \eqref{eq:anti-involution-uv-condition}.
The restriction of $\tau$ to the center is an involutive algebra
automorphism $\sigma$.

Conversely, the formulas preserve the relations
$[D,a]=D(a)$ and $[Y,a]=Y(a)$, and condition
\eqref{eq:anti-involution-uv-condition} is exactly what is needed
to preserve $[D,Y]=0$ under reversal of products. Thus they extend
to an anti-automorphism. Since $\tau$ fixes $A$ and $u,v$, one has
\[
\tau^2(D)=-\tau(D)+u=D,
\qquad
\tau^2(Y)=-\tau(Y)+v=Y.
\]
Together with $\sigma^2=\operatorname{id}$, this proves
$\tau^2=\operatorname{id}$.
\end{proof}

The anti-involutions considered here are anti-involutions of the
localized associative algebra $U_F$. The familiar Chevalley
anti-involution of the Takiff Lie algebra, which interchanges
$e\leftrightarrow f$ and $\bar e\leftrightarrow\bar f$ and fixes
$h,\bar h$, cannot extend to $U_F$: since $f$ and $\bar f$ are units
in $U_F$, their images under any anti-automorphism must also be units,
whereas $e$ and $\bar e$ are not units in this localization. More
explicitly, in the differential-operator realization they have
positive differential order: for example,
$[e,x]=h=-2D\ne0$ and $[\bar e,x]=\bar h=-2Y\ne0$, whereas
operators of order zero commute with $x$. The order filtration on
$\mathcal D(A)\otimes\mathbb C[z_0,z_1]$ has associated graded
algebra
$\operatorname{Sym}_A(\operatorname{Der}_{\mathbb C}(A))
 \otimes\mathbb C[z_0,z_1]$, which is a domain. Hence differential
order is additive on nonzero products, and a unit must have order
zero. This confirms that neither $e$ nor $\bar e$ can be the image
of the units $f,\bar f$. Thus the usual Chevalley anti-involution
cannot be used to define a contragredient duality on the localized
category.

Instead, we use formal adjunction on the differential-operator
algebra. This also explains the coefficient module $\Omega_A$ in
Definition~\ref{def:contragredient-dual-R}: a top form records the
volume-form divergence, and its Lie derivative supplies exactly the
zeroth-order term in the formal adjoint. The full $\mathbb C$-linear
dual, even when equipped with this anti-involution, is generally too
large to belong to $\mathcal R$; the $A$-linear dual with values in
$\Omega_A$ is the finite-rank dual compatible with the defining
finiteness property of $\mathcal R$.

For the canonical volume form $\omega=dx\wedge dy$, the resulting
anti-involution satisfies $\tau(h)=-h+4$ and
$\tau(\bar h)=-\bar h$. In particular, it is an anti-involution of
$U_F$, not the restriction of an anti-involution of the original Lie
algebra $\mathfrak g$.

Let $\omega=dx\wedge dy$. If $\eta$ is a nowhere-vanishing
algebraic $2$-form on $\operatorname{Spec}A$, its divergence is
defined by
\[
\mathcal L_\delta\eta
=\operatorname{div}_\eta(\delta)\,\eta,
\qquad \delta\in\operatorname{Der}(A),
\]
where $\mathcal L_\delta$ denotes Lie differentiation.
For $g\in A^\times$, put $\omega_g=g\omega$.

\begin{corollary}\label{cor:formal-adjoint-anti-involution}
For every $g\in A^\times$, the formulas
\begin{equation}\label{eq:formal-adjoint-anti-involution}
\tau_g(a)=a,\qquad
\tau_g(\delta)=-\delta-\operatorname{div}_{\omega_g}(\delta),
\qquad
\tau_g(z_i)=z_i\quad(i=0,1)
\end{equation}
define an anti-involution of $U_F$. In particular, if
$g=cx^p y^q$ with $c\in\mathbb C^\times$ and
$p,q\in\mathbb Z$, then
\[
\tau_g(D)=-D-2-p-q,
\qquad
\tau_g(Y)=-Y-p\,t^{-1},
\qquad t=xy^{-1}.
\]
Every $\tau_g$ fixes $Z_0,Z_1$ and hence fixes the quadratic Casimir
$C_B$ associated with every nondegenerate invariant symmetric form
$B$ in Proposition~\ref{prop:invariant-symmetric-forms-Takiff}.
\end{corollary}

\begin{proof}
The divergence satisfies
\[
\operatorname{div}_{\eta}(a\delta)
=a\operatorname{div}_{\eta}(\delta)+\delta(a),
\qquad
\operatorname{div}_{\eta}([\delta,\xi])
=\delta(\operatorname{div}_{\eta}\xi)
 -\xi(\operatorname{div}_{\eta}\delta).
\]
These identities show that the formal-adjoint assignment in
\eqref{eq:formal-adjoint-anti-involution} reverses products in
$\mathcal D(A)$ and squares to the identity. It acts trivially on
the central polynomial factor, so it extends to $U_F$.
For $\omega=dx\wedge dy$ one has
\[
\operatorname{div}_{\omega}(D)=2,
\qquad \operatorname{div}_{\omega}(Y)=0.
\]
Since $D(g)/g=p+q$ and $Y(g)/g=p t^{-1}$ for
$g=cx^p y^q$, the displayed formulas follow. Finally,
$\tau_g(Z_i)=Z_i$, and the assertion about $C_B$ follows from
\eqref{eq:Casimir-from-invariant-form-Takiff}.
\end{proof}

The following criterion explains why the formal-adjoint choice is
adapted to the category $\mathcal R$. It also records the harmless
freedom of changing the volume form by a unit of $A$.

\begin{proposition}\label{prop:anti-involution-preserving-R}
Assume that the center is fixed pointwise, and let $u,v\in A$ satisfy
$D(v)=Y(u)$. Let $L_{u,v}$ be the rank-one $\mathcal D(A)$-module
whose underlying $A$-module is $A$ and on which
\[
D\cdot r=D(r)-u r,
\qquad
Y\cdot r=Y(r)-v r.
\]
For a finite free $A$-module $M$ equipped with a compatible
$\mathcal D(A)\otimes\mathbb C[z_0,z_1]$-action, define
\[
\mathbb D_{u,v}(M)=\operatorname{Hom}_A(M,L_{u,v}),
\]
with the induced dual connection and with $z_i$ acting by
precomposition with the action of $z_i$ on $M$.
Then $\mathbb D_{u,v}$ sends every localized Verma module into
$\mathcal R$ if and only if there are integers $m,n$ such that
\begin{equation}\label{eq:uv-category-condition}
u=m+n-2,
\qquad v=m t^{-1}.
\end{equation}
In this case $\mathbb D_{u,v}(\Delta_F(\lambda,\bar\lambda))$
is isomorphic to $\Delta_F(-\lambda-4,-\bar\lambda)$ for every
$\lambda,\bar\lambda\in\mathbb C$. Equivalently, the corresponding
anti-involution is the formal adjoint for the volume form
$g\,dx\wedge dy$ with $g=cx^{-m}y^{-n}$.
\end{proposition}

\begin{proof}
On $M(\lambda,\bar\lambda)$ the derivations act by
$D-\lambda/2$ and $Y-\bar\lambda/2$. The dual connection on
$\operatorname{Hom}_A(M,L_{u,v})$, in its natural rank-one
$A$-trivialization, therefore has the actions
\[
D-u+\frac{\lambda}{2},
\qquad
Y-v+\frac{\bar\lambda}{2}.
\]
Every $A$-linear isomorphism between two rank-one free $A$-modules
is multiplication by a unit
$q=cx^m y^n\in A^\times$. Comparing the two connection actions
shows that the only possible parameters $(\lambda',\bar\lambda')$
of a localized Verma module isomorphic to this dual are
\begin{equation}\label{eq:dual-parameters-general-uv}
\lambda'=-\lambda+2u-2(m+n),
\qquad
\bar\lambda'=-\bar\lambda+2v-2m t^{-1}.
\end{equation}
In particular, for these parameters to be scalars, $u$ must be
constant and $v-v_0=m t^{-1}$ for some constant $v_0\in\mathbb C$.
The central elements act on the dual with the same central character
as on the original module, because they are fixed pointwise. Thus
\[
\frac{(\bar\lambda')^2}{2}
=\frac{\bar\lambda^2}{2},
\qquad
(\lambda'+2)\bar\lambda'
=(\lambda+2)\bar\lambda.
\]
These identities are to hold for all $\lambda,\bar\lambda$.
The first, using $\bar\lambda'=-\bar\lambda+2v_0$, forces
$v_0=0$. The second then forces
$\lambda'=-\lambda-4$ (take $\bar\lambda\ne0$).
Substitution in \eqref{eq:dual-parameters-general-uv} gives
$u=m+n-2$ and $v=m t^{-1}$.

Conversely, if these conditions hold, multiplication by
$q=x^m y^n$ identifies the dual connection with the connection
of $M(-\lambda-4,-\bar\lambda)$. The central characters agree:
\[
\chi(-\lambda-4,-\bar\lambda)
=\left(\frac{\bar\lambda^2}{2},
              (\lambda+2)\bar\lambda\right)
=\chi(\lambda,\bar\lambda).
\]
Hence the dual is a localized Verma module. Taking
$g=x^{-m}y^{-n}$ gives exactly the formal-adjoint coefficients
in Corollary~\ref{cor:formal-adjoint-anti-involution}. This proves
the proposition.
\end{proof}

\end{document}